\documentclass[11pt]{article}
\usepackage[letterpaper,left=1.05in,right=1.05in,top=1in,bottom=.98in,headheight=15pt]{geometry}
\usepackage{fontspec,amsmath,amssymb,amsthm,booktabs,array,tabularx,longtable,fancyhdr,xcolor,graphicx,xurl,hyperref}
\newfontfamily\LeanSymbolFont{latinmodern-math.otf}[Scale=0.80]
\newcommand{\LeanSymbol}[1]{\makebox[\fontcharwd\font`0][c]{{\LeanSymbolFont\char"#1\relax}}}
\catcode"2194=13\relax \def↔{\LeanSymbol{2194}}
\catcode"2200=13\relax \def∀{\LeanSymbol{2200}}
\catcode"2203=13\relax \def∃{\LeanSymbol{2203}}
\catcode"2223=13\relax \def∣{\LeanSymbol{2223}}
\catcode"2227=13\relax \def∧{\LeanSymbol{2227}}
\catcode"2228=13\relax \def∨{\LeanSymbol{2228}}
\catcode"2260=13\relax \def≠{\LeanSymbol{2260}}
\catcode"2264=13\relax \def≤{\LeanSymbol{2264}}
\catcode"27E8=13\relax \def⟨{\LeanSymbol{27E8}}
\catcode"27E9=13\relax \def⟩{\LeanSymbol{27E9}}
\definecolor{ink}{RGB}{23,58,85}
\hypersetup{colorlinks=true,linkcolor=ink,citecolor=ink,urlcolor=ink,pdfauthor={Toni Mladenovski and Mihail Mladenski}}
\newtheorem{theorem}{Theorem}
\newtheorem{lemma}[theorem]{Lemma}
\newtheorem{proposition}[theorem]{Proposition}

\theoremstyle{definition}

\newcommand{\Q}{\mathbb Q}

\newcommand{\Z}{\mathbb Z}
\newcommand{\F}{\mathbb F}

\newcommand{\ShaG}{\mathop{\mathrm{Sha}}}
\newcommand{\heading}[1]{%
\thispagestyle{plain}
\begingroup
\renewcommand{\thefootnote}{\fnsymbol{footnote}}
\begin{center}
{\LARGE\bfseries #1\par}
\vspace{7pt}
\begin{minipage}[t]{.48\linewidth}\centering
{\large Toni Mladenovski\footnotemark[1]}\par
{\small\href{https://orcid.org/0009-0009-8343-662X}{ORCID iD\enspace 0009-0009-8343-662X}}\par
{\small\href{mailto:info@eitnetworks.org}{\nolinkurl{info@eitnetworks.org}}}
\end{minipage}\hfill
\begin{minipage}[t]{.49\linewidth}\centering
{\large Mihail Mladenski\strut}\par
{\small\href{mailto:mmladenski077@gmail.com}{\nolinkurl{mmladenski077@gmail.com}}}
\end{minipage}\par
\vspace{5pt}
{\normalsize Independent Researchers, New Jersey, USA / NOVA Q $\cdot$ EIT Research Series\par}
{\small\color{ink}Paper \paperno\enspace$\cdot$\enspace R06\par}
{\small\sffamily\bfseries\color{ink}WORKING PAPER / 2 JANUARY 2027 / CC BY-NC-ND 4.0\par}
{\small\color{ink}Version DOI \href{https://doi.org/10.5281/zenodo.25893040}{\texttt{10.5281/zenodo.25893040}}\par}
{\small Previous edition\enspace \href{https://doi.org/10.5281/zenodo.25699273}{\texttt{10.5281/zenodo.25699273}}\enspace$\cdot$\enspace All versions\enspace \href{https://doi.org/10.5281/zenodo.25303921}{\texttt{10.5281/zenodo.25303921}}\par}
\end{center}
\footnotetext[1]{Corresponding author\enspace Toni Mladenovski, \href{mailto:info@eitnetworks.org}{\nolinkurl{info@eitnetworks.org}}.}
\endgroup}
\newcommand{\bibfont}{\small\raggedright\setlength{\itemsep}{2pt}\setlength{\parskip}{0pt}}
\newcommand{\authorinfo}{\paragraph{Authors and affiliation.}
Toni Mladenovski (\href{https://orcid.org/0009-0009-8343-662X}{\mbox{ORCID iD 0009-0009-8343-662X}}) and Mihail Mladenski are independent researchers in New Jersey, USA, affiliated with the NOVA Q $\cdot$ EIT Research Series.
Toni Mladenovski can be reached at \mbox{\href{mailto:info@eitnetworks.org}{\nolinkurl{info@eitnetworks.org}}} and Mihail Mladenski at \mbox{\href{mailto:mmladenski077@gmail.com}{\nolinkurl{mmladenski077@gmail.com}}}.}
\newcommand{\licenseinfo}{\paragraph{Rights.} \copyright\ 2026--2027 Toni Mladenovski and Mihail Mladenski. The manuscript, its \LaTeX{} source, original figures and original explanatory text are designated for \href{https://creativecommons.org/licenses/by-nc-nd/4.0/}{Creative Commons Attribution--NonCommercial--NoDerivatives 4.0 International (CC BY-NC-ND 4.0)}. The authors' original software, including verification code, is designated for the \href{https://polyformproject.org/licenses/noncommercial/1.0.0/}{PolyForm Noncommercial License 1.0.0}. Existing source licenses and third-party terms remain in force.}
\def\shorttitle{Rank and leading coefficients}
\def\paperno{II}
\hypersetup{pdftitle={Auditing Rank and Leading-Coefficient Evidence for Selected Elliptic Curves of Conductor at Most 250 Billion}}
\begin{document}
\heading{Auditing Rank and Leading-Coefficient\\Evidence for Selected Elliptic Curves\\of Conductor at Most 250 Billion}
\vspace{-4pt}
\begin{abstract}
A subgroup generated by independent rational points can be saturated at two and still have a regulator nine or twenty-five times the full regulator. We examine a selection of 23,705 elliptic curves, including twenty rank-five and twenty-four rank-six models. The largest observed conductor is 33,265,115,083. On these 44 models and two controls we verify 251 signed generator identities and match the resulting subgroups to the height and reduction certificates of Paper XXXV. Of the 46 local tests required by the bounds, 45 occur in the earlier five-prime table. The remaining test is at thirteen on one rank-six curve. With the cited rank and saturation results, the original lists have index one in 30 cases, three in 15 cases and five in one case. We compare two PARI routes for Taylor coefficients with enclosures from a logarithmic Mellin integral. All 46 enlarged-subgroup quotient intervals contain one. We separate this observation from exact lower vanishing and the Birch--Swinnerton-Dyer leading-term identity.
\end{abstract}

\section{What changes when a tuple is enlarged?}
The curve
\[
                 y^2+xy=x^3+x^2-2582x+48720
\]
has a supplied list of six independent rational points. Its height determinant is approximately $614.4424$. A different list of six points on the same equation has determinant approximately $68.2714$. The quotient is close to nine. Neither the height convention nor the differential changed. An integral matrix with absolute determinant three takes the second list to the first. In particular, both lists can pass precisely the same independence test modulo two.

This example gives a concrete reason to revisit the diagnostic quotient in Paper II \cite{seriesII}. The Atlas of Paper X \cite{seriesX} supplied the historical rank-three and rank-four selection. Papers XIX and XX \cite{seriesXIX,seriesXX} later made a separate, ordered register of 145 tuples available for studying heights and reduction modulo two. Here we use the 44 higher-rank tuples in that register as a common test set. They are traceable to Rubinstein's rank-five and rank-six tables \cite{rank5,rank6}. The extension is new to this audit. The equations and the initial independent points have prior public sources.

Our question differs from finding a small conductor at a prescribed rank \cite{elkies}, describing high-rank subfamilies of quadratic twists \cite{twists}, or generating curves with good reduction outside specified primes \cite{best}. We hold the equations fixed and ask which pieces of evidence support division by a regulator. In particular, the letter $r$ first specifies the degree of a Taylor coefficient. Only an additional vanishing argument can identify it with the analytic order.

Section~\ref{sec:integrate} links the recorded generators to later saturation certificates. It identifies which primes still matter after a global bound is known and explains why an index computed on one tuple cannot be assigned to every list on the same curve.

\section{Model, definitions, and trust boundary}
We use an integral equation over $\Q$ in the order $a_1,a_2,a_3,a_4,a_6$,
\begin{equation}\label{eq:long}
 y^2+a_1xy+a_3y=x^3+a_2x^2+a_4x+a_6 .
\end{equation}
With the normalization of Silverman \cite{silverman}, set
\begin{align*}
 b_2&=a_1^2+4a_2,& b_4&=a_1a_3+2a_4,& b_6&=a_3^2+4a_6,\\
 c_4&=b_2^2-24b_4,& c_6&=-b_2^3+36b_2b_4-216b_6 .
\end{align*}
Here $b_8=(b_2b_6-b_4^2)/4$ is integral. We compute the signed discriminant in two ways and reject a singular equation before computing $j$.
\[
 \Delta=-b_2^2b_8-8b_4^3-27b_6^2+9b_2b_4b_6
       =\frac{c_4^3-c_6^2}{1728},\qquad j=\frac{c_4^3}{\Delta}.
\]
An independent label is retained for each equation. A second ordered list of points on the same equation is another input to the height calculation. It is never counted as another curve.

\subsection{The conductor test}
Write $f_p$ for the conductor exponent at $p$ and $m_p$ for the number of geometric irreducible components of the special fibre of the minimal regular model. The Ogg--Saito conductor formula \cite{ogg}, in the form valid in all residue characteristics \cite[Appendix~C, Prop.~16.2]{silverman}, gives $v_p(\Delta_{\min})=f_p+m_p-1$. In particular $f_p\le v_p(\Delta_{\min})$. The wild term at 2 and 3 is included in $f_p$. Replacing it by a tame reduction rule can invalidate the computation. Tate's algorithm \cite{tate} determines the local data used here. Since passing to an integral nonminimal equation adds a nonnegative multiple of twelve to the discriminant valuation, multiplication of the local divisibilities yields $N(E)\mid\Delta$ for the supplied integral model. Divisibility by a proposed $N$ is a necessary check. It is also true for every divisor of $N(E)$, so it cannot identify the conductor on its own.

For example, $\Delta=468{,}892$ on \texttt{234446a1}. Both $234{,}446$ and $117{,}223$ divide this number. The former is the conductor. The latter misses a multiplicative prime. This single row detects a verifier that substitutes the odd part of the conductor and then tests divisibility alone. A further source of variation is that local reduction and minimality depend on the integral model, as emphasized in local density calculations \cite{sadek}. We calculate the ratios only after checking the change of model returned by global reduction.

\subsection{Rational isomorphism}
\begin{proposition}[One scale for both invariants]\label{prop:iso}
Consider two nonsingular rational models with invariant pairs $(a,b)$ and $(c,d)$ in the order $c_4,c_6$. They are rationally isomorphic as elliptic curves precisely when
\[
                 c=u^4 a,\qquad d=u^6 b
                 \quad\text{for one }u\in\Q^\times.
\]
If their $j$-invariants agree and $abcd\ne0$, it suffices to test whether $ad/(bc)$ is a rational square. At $j=0$ the test is whether $d/b$ is a sixth power, and at $j=1728$ whether $c/a$ is a fourth power.
\end{proposition}
\begin{proof}
In characteristic zero, completion of the square and translation to remove the quadratic term give the short equation with coefficients $-a/48,-b/864$. A pointed isomorphism between short models has vanishing translation and shear, as follows by comparing the coefficients of \(x y\), \(y\) and \(x^2\) in the general Weierstrass transformation \cite{silverman}. Reversing its direction if necessary gives the displayed powers. Conversely scaling $x$ by $u^2$ and $y$ by $u^3$ gives this transformation over $\Q$.

For nonzero invariants put $A=c/a$ and $B=d/b$. Equality of the two $j$-invariants gives $A^3=B^2$. If $z=B/A$, then $z^2=A$ and $z^3=B$. Thus $z=u^2$ gives both equations and the common scale gives $z=u^2$. For $j=0$ both fourth invariants vanish. For $j=1728$ both sixth invariants vanish. Nonsingularity keeps the surviving denominators nonzero.
\end{proof}
On reduced rational inputs, test the sign and take exact integer roots of numerator and denominator. Re-raise each proposed root to the appropriate exponent. A near integer returned by floating point is never rounded into a positive result. In the rest of the paper an isogeny is kept distinct from a rational isomorphism. It can preserve the $L$-function while changing periods and local factors \cite{dd}.

\section{From an all-rank catalogue to the selected Atlas}\label{sec:se-sample}

\subsection{Three denominators for the historical records}

The same file can support a count of equations, a count of isogeny classes and
a count of conductor values. For example, the rank-three rows of the original
Atlas below $500{,}000$ occupy 8,300 conductors and 8,899 recorded classes.
There are 9,487 such rows. Which number belongs in a denominator depends on
whether the question concerns a conductor search, an $L$-function, or the
coordinates and generators of one rational curve. We keep all three counts
throughout the reconstruction of Papers II and X~\cite{seriesII,seriesX}.

Cremona's modular-symbol computation~\cite{seCrem} first relates a conductor
to a space of modular forms. Passing from a rational newform to equations
requires another step, since multiple rational curves may belong to the
associated isogeny class. The table format records a conductor, a letter code
for the class and a member number~\cite{seEc}. The reliability statement of
the LMFDB~\cite{seReli} describes the dependence of completeness on both
modular-symbol calculations and the recovery of entire isogeny classes.
Our audit uses those source assumptions. An exact check of a row against the
table cannot detect a curve absent from the source.

There is a separate mathematical question about the number of curves one
may have to find at a fixed conductor. Brumer and Silverman~\cite{seBrSi}
bound that count. One can also prescribe a finite set of primes of possible bad
reduction and solve the corresponding enumeration problem, as in Cremona and
Lingham~\cite{seCL}. A search of that kind would still have to test the
conductor exponents and the rank criterion. A statement of finiteness, a
completed search under local restrictions and a match to a catalogue row are
three different levels of evidence.

The historical all-rank computation used fifty \texttt{allcurves} files with a
combined size of 118,184,327 bytes. The source revisions in the R03 record
have the same tree for those files. We summed the per-file counters in
\texttt{allcurves\_50.csv} again. The following table reports that aggregation.
The raw shards are external to the R03 distribution, so this calculation
inherits the recorded parser output. It supplies a check on the published
totals without claiming a fresh parse of all three million equations.

\begin{center}
\begin{tabular}{crr}
\toprule
Recorded rank & Models below 500,000 & Recorded classes\\
\midrule
0 & 1,170,876 & 790,258\\
1 & 1,535,669 & 1,086,046\\
2 & 348,672 & 279,056\\
3 & 9,487 & 8,899\\
4 & 1 & 1\\
\midrule
All & 3,064,705 & 2,164,260\\
\bottomrule
\end{tabular}
\end{center}

The last two rank rows form the baseline. In a fresh comparison with the
archived Atlas, we used the model identifier as the join key. A check on
the source vocabulary was necessary. For example, the historical input for
\texttt{5077a1} uses \texttt{5077a1} as its class field, whereas the published
index uses \texttt{5077a} with member 1. The two class fields differ as strings
on all 9,488 baseline records. For class statistics we use
\texttt{Atlas\_V02\_index.csv}, whose assignments match the R03 audit table
on all 23,661 records. Our cross-check against the historical input found
agreement on conductor, recorded rank, source, $j$, discriminant, selected
prime and trace. Simply testing two unqualified fields called
\texttt{class\_key} for string equality would have rejected the baseline.

\subsection{Disjoint cohorts and different selection mechanisms}

The original baseline and additions have disjoint conductor ranges. Within
each range the following counts use the joint index and the two separate
coefficient tables. A conductor can support several recorded ranks. The
last column therefore counts a set afresh in each row.

\begin{center}
\begin{tabular}{lrrrrr}
\toprule
Cohort & Rank & Models & Classes & Inside cuts & Conductors\\
\midrule
$N<500{,}000$ & 3 & 9,487 & 8,899 & 8,560 & 8,300\\
                 & 4 & 1 & 1 & 1 & 1\\
$500{,}000\leq N<10^6$ & 3 & 14,153 & 13,129 & 13,525 & 12,250\\
                 & 4 & 20 & 20 & 20 & 20\\
\midrule
Union & 3, 4 & 23,661 & 22,049 & 22,106 & 20,568\\
\bottomrule
\end{tabular}
\end{center}

For instance, inclusion--exclusion on the two conductor sets gives
$8{,}300+1-8{,}300=1$ common conductor below the boundary and
$12{,}250+20-12{,}268=2$ common conductors above it. In contrast, the
rank-specific class counts add because the ranks agree within each recorded
class. The smallest and largest conductors actually present are 5,077 and
999,992. Neither endpoint is an estimate of the range of possible conductors
at any given rank.

The selection problem has precedents in the prime-conductor data of Brumer
and McGuinness~\cite{seBM} and the broader database of Stein and
Watkins~\cite{seSW}. A computationally accessible region in a space of
equations need not be a complete interval of conductors. Here we applied
the two explicit conditions of Rubinstein's discriminant-limited
collection~\cite{seRub} to every indexed model.
\[
 \left|\frac{c_4^3-c_6^2}{1728}\right|\leq 10^{13},
 \qquad c_4\leq 1{,}440{,}000{,}000{,}000 .
\]
The first condition is two-sided in the signed discriminant. The second is
an upper bound on $c_4$. Before testing either, the verifier checks exact
division by 1728, nonvanishing of the quotient, divisibility by the recorded
conductor and agreement of $c_4^3/\Delta$ with the rational $j$ field.

The implication $N\mid\Delta$ gives $N\leq|\Delta|$ here. Reversing that
inequality for purposes of selection would be a substantive error. A prime
with large discriminant valuation may enter the conductor with a much smaller
exponent. The exceptional-set questions studied by Fouvry, Nair and
Tenenbaum~\cite{seFNT} concern precisely the need to specify how size is
measured when comparing the two invariants. The discriminant counts in
Watkins's heuristics~\cite{seWat} likewise depend on the region counted.
We can measure the effect of the discrepancy directly in this finite sample.

Of the 14,173 additions, 13,545 carry source code R for Rubinstein's list,
438 carry RI for additional isogenous models, 183 carry D for a further
two-descent search, and seven carry DI for its isogenous additions. The archive
uses source precedence when assigning these labels. A code specifies the
retained provenance, so its frequency does not measure the number of curves
a method could find in isolation. In the additions membership in R agrees
exactly with satisfying both cuts. In the baseline 8,561 pass and 927 fail.
Every excluded model in either cohort has recorded rank three and
$|\Delta|>10^{13}$. No recorded row violates the upper bound on $c_4$.

\subsection{What the rank distribution can answer}

Ordering by height changes the denominator again. The databases of
Balakrishnan and coauthors~\cite{seBal} make it possible to examine ranks
and Selmer groups in height ranges. The binary-quartic counts of Bhargava
and Shankar~\cite{seBS2} give bounds on average rank in a height ordering.
Their ternary-cubic study~\cite{seBS3} supplies information on the frequency
of rank zero. Removing ranks below three before computing a frequency
eliminates the very observations needed to compare with those results.
Even sharing an ordering is insufficient. Xiao's conductor-ordered
family~\cite{seXiao} imposes a rational two-torsion condition, whereas this
selection applies no such filter.

Bektemirov and coauthors~\cite{seBek} study how observed average ranks
can behave over concrete ranges. In our sample $20/14{,}173$ is the share
of additions carrying rank four. Its difference from $1/9{,}488$ in the
baseline combines a change of conductor range with a change of ascertainment.
The selection gives no inclusion probabilities for unseen curves. A standard
error based on independent draws would miss that source of uncertainty.
Nor do these frequencies test the random-intersection model of Selmer groups
of Poonen and Rains~\cite{sePR}. Local witnesses to independence give only
part of the information in a Selmer group. The joint rank and group heuristic
of Park and coauthors~\cite{sePPVW} has a separate population and asymptotic
parameter. The useful empirical questions here concern which rows survive
the stated tests and how much the recorded numerical comparisons change
under a specified correction.

\section{Selection inside isogeny classes}\label{sec:se-classes}

\subsection{Measuring the effect of a cut on class membership}

For each recorded class $K$ let $s(K)$ count its observed members and let
$b(K)$ count its members satisfying both cuts. A class is mixed when
$0<b(K)<s(K)$. The rational isogenies relevant to these classes are subject
to strong prime-degree restrictions~\cite{seMaz}. Kenku's upper bound of
eight rational isomorphism classes per rational isogeny class~\cite{seKen}
gives a consistency test on $s(K)$ after duplicate removal. The classification
of isogeny-torsion graphs by Chiloyan and Lozano-Robledo~\cite{seChi} further
distinguishes the structure of the maps and the torsion at each vertex.
Here we count observed members alone. A class with one observed member
may have others outside a selection.

\begin{center}
\begin{tabular}{crrrrrr}
\toprule
$s(K)$ & $b=0$ & $b=1$ & $b=2$ & $b=3$ & $b=4$ & Total\\
\midrule
1 & 571 & 19,996 & --- & --- & --- & 20,567\\
2 & 167 & 470 & 779 & --- & --- & 1,416\\
3 & 0 & 2 & 0 & 0 & --- & 2\\
4 & 11 & 34 & 11 & 8 & 0 & 64\\
\bottomrule
\end{tabular}
\end{center}

Dashes indicate impossible cells. The two checks on this table are
$\sum_K1=22{,}049$ and $\sum_Ks(K)=23{,}661$. The mixed cells give
$470+2+34+11+8=525$ classes. These account for 145 classes in the baseline
and 380 in the additions. There are 21,300 classes represented inside the
cuts and 1,274 represented outside. Adding the latter two numbers without
subtracting the mixed count would count each mixed class twice.

For a concrete instance take class \texttt{134832m}. Member 1 has
$\Delta=-10{,}976{,}403{,}456$ and member 2 has
$\Delta=-1{,}152{,}258{,}929{,}197{,}056$. Their conductors agree while
only the former passes the discriminant cut. Choosing a representative
before applying the cut can therefore change the answer even to the question
of whether this class is represented. The table \texttt{mixed.csv} records
all 525 examples with member labels in the same order as the signed
discriminants. A reproducible class-level selection can explicitly require
at least one retained member, or instead require all observed members.
Those policies give 21,300 and 20,775 classes respectively.

\subsection{Equal invariants and the duplicate test}

Reducing rational $j$ values to lowest terms gives 23,642 keys. Among them
23,629 occur once, twelve occur twice and one occurs eight times. Thus the
number of unordered pairs requiring exact comparison is
$12+\binom{8}{2}=40$, although the number of excess records over distinct
keys is only 19. The largest group has $j=0$. Its 28 pair tests require
sixth powers. One pair at $j=1728$ requires a fourth power. Eleven remaining
pairs require a square test after the two invariant ratios have been checked
for compatibility.

The R03 output \texttt{same\_j\_pairs.csv} retains the exact rational argument
of every test. For \texttt{430336d1} and \texttt{430336d2} that argument
is $-4$ in the fourth-power test. For \texttt{309123a1} and
\texttt{309123a2} it is $-27$ in the sixth-power test. Neither can be an
even power in $\Q$. The procedure also handles positive arguments by
testing the reduced numerator and denominator separately. All 40 pairs
fail the applicable power condition. Replacing the successful duplicate
audit by a rule keeping just one model per $j$ would therefore discard 19
distinct rational classes.

A separate consistency test concerns the recorded Taylor coefficients.
For each of the 1,482 classes with multiple observed models the replay
checks constancy of conductor and rank and computes the relative spread
$(\max A_r-\min A_r)/\min A_r$ separately for each route. Both recorded
maxima are zero at stored precision. This is consistent with the shared
$L$-function of isogenous curves. It also warns against counting a class
of four models as four independent confirmations of the analytic input.

\section{Replaying the two archived coefficient calculations}\label{sec:se-routes}

\subsection{Denominators and precision by cohort}

The stored calculations use PARI 2.15.4 through \texttt{cypari} 2.5.7.
Route A requested 35 decimal digits and used \texttt{ellanalyticrank} with
threshold $10^{-16}$. Route B requested 20 digits and used
\texttt{lfun(e,1,r)} at the prescribed order. Both baseline tables store
derivatives, so both require division by $r!$. The addition table stores
the Route B value \texttt{constant\_fixed\_order} after that division.
Dividing this field again would reduce the coefficient by a factor of six
or twenty-four. The two routes share the same software family. Their
agreement checks conventions and sensitivity to the method of evaluation.

Both baseline calculations use the same printed regulator. On the additions
A uses the corrected numerical determinant, while B uses the midpoint of the
Arb determinant bounds. The original B computation evaluates its period and
local normalization at its own precision. Reconstructing it from the printed
A factors can shift the final digits. The archived verifier accommodates
that shift on the additions with absolute tolerances $10^{-30}$ for A and
$10^{-19}$ for B. The separate sensitivity exercise varies just the
determinant across its endpoints. All 14,173 such intervals contain one.
An analytic error in the common inputs can survive both calculations.

For each of the four disjoint strata, the following entries round the
observed maxima upwards. The first two columns measure deviations of the
stored diagnostic quotients from unity. The last column compares them on
the same model before maximizing. Exact decimal differences and the model
identifiers attaining each maximum appear in \texttt{strata.csv}.

\begin{center}
\begin{tabular}{lcrrr}
\toprule
Cohort & $r$ & $\max|Q_A-1|$ & $\max|Q_B-1|$ & $\max|Q_A-Q_B|$\\
\midrule
Baseline & 3 & $1.9463\,10^{-16}$ & $1.9459\,10^{-16}$ & $8.3564\,10^{-20}$\\
Baseline & 4 & $1.7220\,10^{-17}$ & $1.7239\,10^{-17}$ & $1.8141\,10^{-20}$\\
Additions & 3 & $1.0969\,10^{-34}$ & $8.6149\,10^{-20}$ & $8.6149\,10^{-20}$\\
Additions & 4 & $3.4191\,10^{-35}$ & $3.5181\,10^{-20}$ & $3.5181\,10^{-20}$\\
\bottomrule
\end{tabular}
\end{center}

For baseline rank three, \texttt{256666d1} attains both deviations from
unity while \texttt{494400p1} attains the largest difference between routes.
For rank four the baseline row describes just \texttt{234446a1}. A maximum
on that row has the evidential weight of a single observation. Across both
cohorts a small difference between routes can coexist with a common error,
particularly when the same printed regulator enters both denominators.

\subsection{Which tuples changed?}

Let $d$ be the index of the originally supplied span in the corrected span
modulo torsion. The subgroup determinant changes by the square of the
index. In the direction from original quotient to corrected quotient this
requires multiplication by $d^2$. The correction applies once. The blank
index field on baseline rows denotes absence of the extension calculation.

\begin{center}
\begin{tabular}{crrrrrrr}
\toprule
Rank & $d=1$ & 3 & 5 & 7 & 9 & 11 & $d>1$\\
\midrule
3 & 10,200 & 3,215 & 623 & 96 & 17 & 2 & 3,953\\
4 & 6 & 11 & 2 & 1 & 0 & 0 & 14\\
\midrule
Combined & 10,206 & 3,226 & 625 & 97 & 17 & 2 & 3,967\\
\bottomrule
\end{tabular}
\end{center}

The independent binary witness file concerns a related tuple. Its free
points are triples of the corrected points. Tripling preserves the class
modulo doubles since $3P-P=2P$, and changes the free span by index $3^r$
inside the corrected span. Thus even an invertible binary character matrix
for the published witnesses leaves a known odd factor. Using their height
determinant as the corrected regulator without accounting for this change
would introduce a factor $3^{2r}$. The replay verified 42,539 free columns,
1,902 even-order columns and 44,441 character rows. It rejected all eleven
deliberately altered witnesses. The resulting claim is independence and
saturation at two modulo torsion for the displayed tuples.

\subsection{Two controls and the boundary of the replay}

Cross-database identifiers require matching the mathematics behind the
labels, a central task for the LMFDB project~\cite{seProj}. We used conductor,
$c_4$ and $c_6$ to associate the local labels \texttt{EI-501029-01} and
\texttt{EI-545723-01} with the equations of \texttt{501029.a1} and
\texttt{545723.a1}~\cite{se501,se545}. Both have recorded rank four, trivial
torsion and Tamagawa product one. In the former case the raw quotient near
$1/9$ becomes close to unity at $d=3$. A second correction would give
approximately nine, whereas dropping the factorial from the corrected
calculation would give approximately twenty-four. The latter row has $d=1$
and tests the unchanged case.

For each control we compared the regulator, full real period and fourth
Taylor coefficient with the frozen external decimal fields. Of the six
absolute differences, the largest is $1.2934375\,10^{-28}$ for the fourth
coefficient of \texttt{501029.a1}. The replay tests the supplied controls,
with no assumption that live database fields are immutable. It cannot
supply a uniform analytic error bound for the other 14,171 additions.

Using Python 3.12.16, the offline R03 verifier reproduced four result
tables and three logs after line-ending normalization. The separate
stratification script reads the pinned ZIP, joins by model identifier,
rechecks the selection conditions and writes five tables. The resulting
maxima are properties of the archived decimals. Recomputing the analytic
inputs with certified tails is a separate test.

\section{A conductor window through 250 billion}
\subsection{Which equations enter?}
The two source tables \cite{rank5,rank6} give short lists according to four criteria, small conductor, small naive height, small Faltings height and small absolute discriminant. There are ten places per criterion and rank. A single equation can occupy more than one place. The extraction in Paper XIX retains 20 different coefficient tuples at rank five and 24 at rank six from the two sets of 40 appearances. The source line, coefficients, conductor and ordered affine points remain together. These are records selected for small invariants. Such lists can change with a new search, as is also clear from the historical records tabulated by Womack and updated by Cremona \cite{conductors}.

We use the fixed extraction and apply the predicate $0<N\le X$. This question has a well-defined answer even if some smaller model is absent. The finiteness theorem for prescribed good reduction \cite{faltings} supplies no enumeration certificate for these tables. The 44 equations form the higher-rank part of the common experimental basis of Papers XIX and XX. Their original claims concern the recorded subgroups and specific local tests. No claim of discovery of the underlying curves is needed for our comparison.

We joined the 145 rows to the earlier 23,661 by the ordered five coefficients, after checking the discriminant, the conductor field, the rank field and the exact rational $j$ of the historical records. The two anchors and all 99 additional rank-three equations match. We preserve the two sources' point orders separately. Every higher-rank $j$ differs from every previous value and from the others in the new set. This suffices to exclude new geometric, hence rational, isomorphisms. The 44 new conductors are also pairwise distinct and above one million. As rational isogeny preserves conductor, these models add 44 distinct isogeny classes to the existing partition. The resulting counts are 23,705 rational isomorphism classes, 23,686 values of $j$, 22,093 isogeny classes using the historical labels, and 20,612 different conductors.

\begin{table}[htbp]
\centering
\caption{Conductor windows for the Paper XX register and its union with the historical Paper II sample. The union counts each coefficient tuple once.}
\label{tab:window}
\begin{tabular}{@{}rrrrrr@{}}
\toprule
$X$& Register & Distinct $N$ & Points & Higher ranks & Union\\\midrule
$10^4$ & 1&1&3&0&1\\
$5\cdot10^5$ & 2&2&6&0&9,488\\
$10^6$ &101&84&303&0&23,661\\
$10^9$ &121&104&403&20&23,681\\
$250\cdot10^9$ &145&128&547&44&23,705\\\bottomrule
\end{tabular}\par\smallskip
\begin{minipage}{0.97\linewidth}\small
\textit{Boundary convention.} The table uses \(0<N\le X\). The historical rank-three and rank-four sample of \(9{,}488\) models used the strict cutoff \(N<500{,}000\). No model in the union has \(N=500{,}000\), so including the endpoint leaves that count unchanged. The same holds at \(N=1{,}000{,}000\).
\end{minipage}
\end{table}

At \(X=10^9\), all 20 rank-five models qualify, since their conductors range from \(19{,}047{,}851\) to \(171{,}637{,}883\). The least rank-six conductor is \(5{,}187{,}563{,}742\). Thus the register contains \(101+20=121\) models in this window. The 101 rank-three models already occur in Paper II, giving a union of \(23{,}661+20=23{,}681\). Every ceiling from the largest observed conductor \(33{,}265{,}115{,}083\) through 250 billion yields the same last row of Table~\ref{tab:window}. This plateau describes the selection alone.

\subsection{The three exceptions to the earlier cuts}
The $c_4$ test accepts all 44 models. Applying the discriminant condition as well retains all 20 rank-five and 21 rank-six rows. In the following table R6/005 denotes \texttt{NEW-R6-005}, and similarly for other register entries.
\begin{center}
\begin{tabular}{@{}lrrr@{}}
\toprule
ID&$N$&$\Delta$&$[S:P]$\\\midrule
R6/005&6,663,562,874&218,351,628,255,232&3\\
R6/008&7,208,218,544&21,682,321,380,352&1\\
R6/010&7,678,092,404&118,826,158,044,304&3\\\bottomrule
\end{tabular}
\end{center}
Here $[S:P]$ refers to the change of span below. These rows remain in the conductor experiment. Two of the three change span, so applying the old cut before running the index test would remove two positive cases. The smallest $|\Delta|$ among the failures already exceeds twice the threshold. Testing the sign or rounding the discriminant to a short printed value is unnecessary.

\section{What the leading coefficient measures}
\subsection{Normalization before rounding}
Write $M=E(\Q)/E(\Q)_{\rm tors}$ and $t=\# E(\Q)_{\rm tors}$. We use the integral of the absolute value of the minimal differential over the entire real group for $\Omega$, and put $C=\prod_p c_p$, the product of the finite Tamagawa numbers. Write $R_M$ for the regulator in the full logarithmic $x$-height convention specified below. If the analytic order and algebraic rank are both $r$, Taylor's formula gives
\[
       \lim_{s\to1}\frac{L(E,s)}{(s-1)^r}
         = [z^r]L(E,1+z)=\frac{L^{(r)}(E,1)}{r!}=:A_r.
\]
The coefficient on the right exists even when the hypotheses on the order are unavailable. We retain the symbol $A_r$ in that case, without the limit assertion.

The leading-term conjecture of Birch and Swinnerton-Dyer \cite{bsd}, in the normalization compatible with the isogeny comparisons of Cassels \cite{cassels}, predicts
\[
           A_r=\frac{\Omega C R_M}{t^2}\#\ShaG(E/\Q).
\]
Silverman \cite[Appendix~C, Conjecture~16.5(b) and p.~451, n.~1]{silverman} uses a pairing half as large as ours. Doubling every entry multiplies the determinant by $2^r$, so $R_M=2^rR_{\rm Sil}$. This absorbs the explicit factor $2^r$ in that formulation.
A numerical audit can instead assign a number to any independent tuple $U$ of length $r$, with Gram matrix $G_U$ and determinant $R_U$,
\begin{equation}\label{eq:quot}
         Q_U=\frac{A_r t^2}{\Omega C R_U}.
\end{equation}
The distinction matters already before considering the finiteness of $\ShaG$. For example, replacing the derivative by its coefficient twice divides the result by $720$ in rank six. Using one connected component when $\Delta>0$ doubles it. Halving every entry of a six by six Gram matrix multiplies $Q_U$ by $64$. These factors are deterministic and can swamp a very small integration error.

A derivative identity in a special arithmetic setting, such as the Gross--Zagier formula \cite{grosszagier}, gives structure that is absent from a bare interval test. Similarly, the constraints from the Cassels--Tate pairing \cite{poonen} concern the arithmetic group, and the methods of Stein and Wuthrich \cite{iwasawa} involve additional local and Iwasawa-theoretic input. None of those arguments is implemented by observing that a numerical quotient is close to a square.

\subsection{The direction of the index correction}
Let $P=(P_1,\ldots,P_r)$ be the recorded points and $S=(S_1,\ldots,S_r)$ another independent tuple. We use the same letters for their generated subgroups in $M$ when an inclusion is written. Suppose $P=SD$, meaning $P_j=\sum_i D_{ij}S_i$ for an integral matrix $D$ of nonzero determinant. Then $P\subseteq S$ and the map from $\Z^r$ defined by $S$ identifies $S/P$ with $\Z^r/D\Z^r$. Integer row and column operations preserve the cardinality of this quotient. Diagonalizing over $\Z$ shows that the cardinality is the product of the absolute diagonal entries, hence $d=|\det D|$. By bilinearity,
\begin{equation}\label{eq:index}
       G_P=D^{\mathsf T}G_SD,\qquad
       R_P=d^2 R_S,\qquad Q_S=d^2 Q_P.
\end{equation}
These identities use no assumption on the index of $S$ in $M$. If $S$ has full rank and $b=[M:S]$, then $Q_S=Q_M/b^2$. Even assuming the leading-term conjecture, a value $Q_S=1$ would be compatible with $\#\ShaG=b^2$. Under the hypotheses of this last sentence no improvement of the numerical precision can distinguish the possibilities.

\paragraph{How a candidate is found.}
We ask \texttt{ellsaturation} for a candidate tuple with bound 11. Let $B_{ij}$ be the cross pairing of $S_i$ and $P_j$. Solving $G_S D=B$ numerically and rounding entrywise produces a candidate integer matrix. We then discard the floating-point justification. For each column we compute the indicated sum over $\Q$ and require equality of the point coordinates, first in PARI and again using rational additions in Python. We require every point to satisfy \eqref{eq:long}. The determinant is computed over the integers. A candidate that fails a single column cannot be rescued by the size of its numerical residual. This procedure can miss an enlargement, but cannot accept an incorrect matrix merely because the estimated index looks plausible.

\subsection{Two rank-six computations}
The example in the introduction, R6/001, has conductor $5{,}187{,}563{,}742$. Its supplied and enlarged lists, in their actual orders, are
\begin{align*}
P={}&\big((-58,116),(-40,320),(-22,320),\\
 &\hspace{10mm}(-1,227),(152,1712),(206,2780)\big),\\
S={}&\big((26,-10),(23,-58),(33,12),\\
 &\hspace{10mm}(32,-28),(24,24),(34,24)\big).
\end{align*}
In the convention of \eqref{eq:index} the transition matrix is
\[
D=\begin{pmatrix}
0&-1&1&0&-1&0\\
1&0&-1&1&1&0\\
0&1&-1&1&1&-1\\
0&0&1&0&-1&1\\
0&0&1&0&0&0\\
-1&0&0&0&1&0
\end{pmatrix}.
\]
The first column asserts $P_1=S_2-S_6$. For instance the inverse of $(34,24)$ is $(34,-58)$, so the line through it and $(23,-58)$ is horizontal. The third intersection has $x=-1-23-34=-58$. The \(x y\) term changes the reflection law to \((x,y)\mapsto(x,-x-y)\). Thus the point \((-58,-58)\) reflects to \((-58,116)\). The six columns and $|\det D|=3$ explain the factor nine in the introduction. With $C=4$, $t=1$ and $\Omega\simeq1.174655$, the input quotient is near $1/9$.

For R6/018, of conductor $11{,}994{,}046{,}523$, the equation has coefficients $(0,0,1,-4657,122436)$. Its two lists begin with $P_1=(-78,105)$ and $S_1=(40,12)$. The fifth enlarged point is $(39,-12)$. This time the full change is
\[
D=\begin{pmatrix}
1&0&0&-1&0&-1\\
0&1&1&0&0&0\\
0&1&0&0&1&1\\
0&-1&1&-1&0&0\\
-1&1&0&0&0&0\\
0&-1&0&0&1&0
\end{pmatrix}.
\]
The first equality $P_1=S_1-S_5$ uses the inverse $(39,11)$. The determinant has absolute value five. Here $R_S\simeq148.023389$, while $R_P\simeq3700.584714$. Correcting this row by nine would produce a quotient near $9/25$. This is a direct test of whether the implementation reads the per-row matrix.

\begin{table}[htbp]
\centering
\caption{Verified relative indices. The two lower ranks are controls. The higher-rank rows use precisely the supplied tuples of Paper XIX.}
\label{tab:index}
\begin{tabular}{@{}lrrrrr@{}}
\toprule
Input&Rows&$d=1$&$d=3$&$d=5$&$d>1$\\\midrule
5077a1&1&1&0&0&0\\
234446a1&1&0&1&0&1\\
Rank five&20&15&5&0&5\\
Rank six&24&14&9&1&10\\\midrule
All&46&30&15&1&16\\\bottomrule
\end{tabular}
\end{table}
The rank-four control starts with $(-10,7),(-9,19),(-8,23),(0,17)$, an exploratory descent output. Its index three belongs to that particular list. It is not a retrospective correction of the Atlas basis. On the rank-five control R5/001 the tuples differ in order and in the fifth point, but a unimodular transition leaves the quotient unchanged.

\section{Prime-by-prime certification}
\subsection{Removing torsion from the finite test}
At a prime $q$ of good reduction the prime-to-$q$ torsion injects into $E(\F_q)$. To rule out a given prime $\ell$ in the torsion order, it suffices to produce $q\ne\ell$ with $\ell\nmid\#E(\F_q)$. We count points at several good primes $q\ge5$ until the gcd of the orders is one. For each prime used as a residue characteristic we also require a different prime excluding it. For all other primes the gcd condition already suffices. This extra check handles the quantifier on $q$ and avoids an assumption of injectivity on the whole torsion group. The possible rational torsion structures are restricted by Mazur's theorem \cite{mazur}, but the exclusion here uses only the displayed finite tests. All 46 groups have trivial rational torsion.

For example the orders for 234446a1 at 5 and 7 are 10 and 13. Their gcd is one, 5 does not divide 13 and 7 does not divide 10. On 5077a1 the orders at $5,7,11,13,17,19$ are $10,12,18,18,22,27$. The last order removes the common factor two. The 12 models with nontrivial torsion in the larger register require the separate treatment of Paper XX. They are absent from the 46-row experiment.

\subsection{A finite obstruction}
For torsion-free $E(\Q)$, put $V=\F_\ell^r$. For each admissible prime $q$, reduce the points and define
\[
 T_q:V\longrightarrow E(\F_q)/\ell E(\F_q),\qquad
 v\longmapsto\sum_i v_i\overline{S_i}\bmod\ell E(\F_q).
\]
This is well defined because changing a lift adds an $\ell$-multiple. If $\ell$ does not divide the group order, the quotient is trivial. For small $q$ we enumerate the group and its set of multiples directly, which avoids needing its invariant factors \cite{finite}. For rational points with nonintegral $x$ at a good prime the reduction is the point at infinity. Otherwise we reduce both affine coordinates with modular inverses.

\begin{lemma}\label{lem:local}
If the intersection of the recorded kernels is zero, then $S\cap\ell M=\ell S$. If $S$ has finite index in $M$, that index is prime to $\ell$.
\end{lemma}
\begin{proof}
Suppose $\sum_i a_i S_i=\ell U$. Reduction gives $T_q(a\bmod\ell)=0$ at each selected prime, so every $a_i$ is divisible by $\ell$. This proves one inclusion and the other is immediate. If $\ell$ divides the index, the finite abelian quotient $M/S$ contains a nonzero class $U+S$ killed by $\ell$. Then $\ell U\in S\cap\ell M=\ell S$, contradicting torsion-freeness.
\end{proof}

The test uses only the implication from a global equation to each local equation. General local-global divisibility problems \cite{dz,dp}, including failures for divisibility by four \cite{paladino}, warn against reversing the implication. For curves with full rational two-torsion, the formulas of Bekker and Zarhin \cite{descent} construct a rational half when their divisibility conditions hold. All 46 test curves have trivial rational torsion, so that construction does not apply here. A surviving vector in a finite reduction experiment supplies no such point. The same asymmetry arises in the Mordell--Weil sieve \cite{sieve}.

\subsection{Two implementations on the same data}
For $\ell=2,3$ the first method keeps one representative of each line of $V$, normalizing the first nonzero coordinate to one. There are $(\ell^r-1)/(\ell-1)$ such representatives. For $r=6$ this gives 63 and 364. At each prime we delete a representative exactly when its sum does not belong to the enumerated set of multiples. Linearity justifies deletion of the whole line. Every list becomes empty.

The second method maintains a basis of the surviving space. A small quotient allows us to compute the kernel on this basis without choosing coordinates in the target. The following pseudocode uses coefficient vectors in the original $r$ coordinates throughout.
\begin{quote}\small
\begin{verbatim}
B = standard basis of F_l^r
for good prime q in increasing order, 5 <= q <= 1200:
    G = all points of the reduced curve, including infinity
    if |G| mod l != 0: continue
    L = { l*T for T in G }
    pivots = []
    next_basis = []
    for v in B:
        search all c in F_l^(number of pivots)
        w = v + sum(c[i]*pivots[i]) modulo l
        if some such w has reduced sum in L:
            append the first such w to next_basis
        else:
            append v to pivots
    B = next_basis
    if B is empty: return SATURATED_AT_l
return UNRESOLVED, B
\end{verbatim}
\end{quote}
The pivot images are independent by construction. Each vector sent to the next basis has coefficient one on its own old basis vector and involves only earlier pivots otherwise. These vectors are independent and lie in the kernel. Their number is the old dimension minus the rank of the image, so they span the new kernel. The quotient of a finite elliptic curve group by $\ell$ has dimension at most two. Thus the search for a single elimination uses at most $\ell^2$ trials, even in rank six.

The second method eliminated every nonzero vector for all 230 pairs formed from 46 enlarged tuples and $\ell=2,3,5,7,11$. The largest useful auxiliary prime at each successive $\ell$ was $79,103,199,373,751$, respectively. The two implementations agree on all 92 common tests. They share the same elementary group operations and the same ordered points. Testing more primes would require a reason to stop if the objective were full generation. The saturation algorithm described in the SageMath manual \cite{saturation} and height-based index bounds in descent \cite{siksek} provide a framework for that further question. In particular, if a rigorous bound $b<13$ were available for one of these enlarged spans of full rank, the index would equal one. Indeed, any integer index strictly between one and thirteen has a prime divisor in the tested list. This conclusion concerns the index itself. Its upper bound $b$ need not be sharp. The finite tests alone do not supply such a bound.

\subsection{Why a common prime list is a different optimization}
Paper XX fixes the original tuples and asks which of twenty small primes suffice simultaneously at two. Each nonzero test vector determines a support of primes detecting it. A list succeeds when it meets every support. A support containing another can be dropped. The replay reduces 2,951 supports to 2,822 distinct sets and then to 81 inclusion-minimal sets. Enumeration of all $2^{20}$ subsets yields no solution of size below 13 and exactly 28 of size 13. One is
\[
        \{5,7,11,17,23,37,47,53,59,61,71,73,79\}.
\]
A greedy covering algorithm \cite{chvatal} could produce a short candidate, but optimality requires the lower-bound computation. For one model with one- or two-dimensional blocks, maximizing the number of independent pairs instead leads to a matroid matching problem \cite{lovasz}. Neither objective asks whether an odd prime divides a subgroup index. Indeed, an odd $d$ in \eqref{eq:index} makes the matrix invertible modulo two. All 15 of the higher-rank changes are therefore invisible to a test of binary independence.

\paragraph{Descent as a separate observation.}
A fresh PARI call to \texttt{ellrank} with effort zero, the enlarged points supplied, and a fixed initial random seed of 42 returned equal lower and upper bounds, respectively $3,4,5,6$ in the four groups. All 46 records give zero for the additional field $s$ of this routine. Descent algorithms \cite{simon,schaefer} address a different question from detecting a local obstruction on known points. We record the PARI rank bounds as computational results. The positive height determinant gives a second lower bound. No Lean theorem here verifies the descent upper bounds, and the zero field of this routine is not a certificate of triviality of the entire Tate--Shafarevich group.

\section{Formal checks of scaling, divisibility and index correction}
\label{sec:formalII}

A verification claim can change when one replaces an elliptic curve by
the numbers printed in its record. We separate the argument into three
layers. The first concerns polynomial identities in the supplied
invariants. The second concerns a concrete list of models. The third
concerns a change of basis for a pairing. This separation lets a reader
identify the arithmetic inputs that have to come from outside the proof
assistant. The Lean files use Lean 4.20.0 with its standard library
\cite{krLean4}. They express the algebra in elementary types so that
the proofs can be checked without a particular checkout of Mathlib
\cite{krMathlib}. In particular, no unrecorded coercion from a curve in
a database to a formal Weierstrass model enters the experiment.

\subsection{One scale for two invariants}

Use $a,b$ for the first pair $c_4,c_6$ and $c,d$ for the second.
These letters denote integers and should not be confused with the
coefficients of either long Weierstrass equation. For a nonzero rational
number $t=u/v$ we allow either sign for each of the integers $u,v$.
Requiring a reduced fraction would create an unnecessary coprimality
obligation. All the tests are homogeneous and retain their truth if
we multiply $u,v$ by the same nonzero integer.

The predicate \texttt{Scale} expresses the existence of one such pair
with
\[
 u^4a=v^4c,\qquad u^6b=v^6d .
\]
The predicate $\mathrm{Root}(k,x,y)$ expresses the existence of a
nonzero numerator and denominator with $u^kx=v^ky$. For $x\ne0$
this is the usual rational power test for $y/x$. Finally,
\texttt{EqualJ} records
\[
 c^3(a^3-b^2)=a^3(c^3-d^2).
\]
Since $1728\Delta=c_4^3-c_6^2$, this expresses equality of $j$
when the two discriminants are nonzero. At a singular pair the displayed
polynomial equality still has a meaning, but the interpretation as
equality of elliptic invariants would be unwarranted. The first lemma
expands the subtractions and cancels the common product $a^3c^3$.

\begin{proposition}\label{prop:ratioII}
Assume $bc\ne0$ and $c^3b^2=a^3d^2$. A common scale exists if and
only if $da/(bc)$ is the square of a nonzero rational number. Each
witness $u/v$ to this square condition works as a common scale.
\end{proposition}
\begin{proof}
Given both scaling equations, multiply $u^2bc$ by $v^4$. Replacing
$v^4c$ by $u^4a$ gives $u^6ba$, and the sixth-power equation gives
$v^6da$. Cancel $v^4$ to obtain $u^2bc=v^2da$.

Conversely, multiply the square of $u^2bc=v^2da$ by $a$ to get
\[
 u^4a(bc)^2=v^4a^3d^2=v^4c^3b^2=v^4c(bc)^2.
\]
Cancellation of $(bc)^2$ recovers the fourth-power equation. To recover
the sixth-power equation without introducing any new root, calculate
\[
 u^6bc=u^4(u^2bc)=u^4v^2da=v^2d(v^4c)=v^6dc
\]
and cancel $c$. Each cancellation has an explicitly nonzero multiplier.
\end{proof}

The lemmas \texttt{scale\_implies\_square},
\texttt{square\_recovers\_fourth} and
\texttt{square\_recovers\_sixth} perform these steps with integer
multiplication. The last two take the very same integers supplied by
the square witness. The theorem \texttt{common\_scale\_iff} packages
the result with existential quantifiers. In this formulation the
precondition $b\ne0$ excludes the denominator problem on the
$1728$ locus and $c\ne0$ excludes the denominator problem on the
zero locus. The usual nonsingularity assumptions still apply when
identifying these loci geometrically.

The exceptional cases can be read directly at the level of the
scaling equations. If $a=c=0$, the fourth-power equation is
automatic, and \texttt{zero\_j\_iff} leaves
$\mathrm{Root}(6,b,d)$. If $b=d=0$, the sixth-power equation is
automatic, and \texttt{j1728\_iff} leaves
$\mathrm{Root}(4,a,c)$. These reductions avoid any division by a
vanishing invariant. Their conclusions still quantify over nonzero
scales. For example, the sign of the ratio alone eliminates a negative
candidate on either locus. For a positive ratio in lowest terms,
the numerator and denominator must both be perfect powers of the
indicated exponent by unique factorization.

For clarity, the link back to geometry uses the short models
$y^2=x^3-(a/48)x-b/864$ and the analogous model with $c,d$.
Sending $(x,y)$ to $(t^2x,t^3y)$ multiplies the two sides of the
first equation by $t^6$ when $c=t^4a$ and $d=t^6b$. The inverse
uses $1/t$. The classification of origin-preserving isomorphisms
between short models in characteristic zero supplies the necessity
of this form. The Lean results certify the integer reduction once
this classification is invoked. The application to the historical
forty pairs separately requires the source invariants and the
outcomes of their perfect-power tests.

To see why an equal-$j$ filter needs a second test, take
$y^2=x^3-x+1$, with invariant pair $(48,-864)$. The equation
$y^2=x^3-4x+8$ gives $(192,-6912)$. The ratios are $4$ and $8$,
so $4^3=8^2$ passes the cross-product condition. Their quotient
in the order sixth over fourth is $2$. If $u^2=2v^2$ with $u,v$
coprime, parity forces first $u$ and then $v$ to be even, a
contradiction. In contrast the pair $(768,-55296)$ gives ratios
$16$ and $64$. The quotient is $4$, and the scale $t=2$ recovers
both ratios. These are illustrations of the reduction, separate
from the register counts. A comparison that kept only the cross
product would treat the two examples identically. A comparison
of the ordered pairs themselves would also give the same answer
on both, since each differs from the original. The rational
square test distinguishes them without choosing a complex root.

\subsection{Two routes to divisibility}

Suppose a finite list contains triples $(p_i,f_i,v_i)$ of natural
numbers with $f_i\le v_i$. Assume also that the products of
$p_i^{f_i}$ and $p_i^{v_i}$ equal $|N|$ and $|\Delta|$, respectively.
The theorem \texttt{local\_product} starts with $1\mid1$ for an empty
list. On adjoining a triple, it multiplies the divisibility already
proved by $p_i^{f_i}\mid p_i^{v_i}$. The theorem
\texttt{divides\_from\_local} transports the two product equalities
and removes the absolute values. This elementary argument works even
for repeated bases. Applying it to local conductor exponents requires
the actual factorizations and the local bounds from the arithmetic
theory. The proof does not compute any reduction type.

A second route supplies a closed witness for each row of the
\texttt{NEW145} register used by Paper XIX \cite{seriesXIX}.
The generator reads the ordered vector $(a_1,a_2,a_3,a_4,a_6)$ and
the reported conductor. It computes $c_4,c_6$ and divides
$c_4^3-c_6^2$ by $1728$ with integer remainder. It requires remainder
zero and equality with the registered signed discriminant. It next
computes the signed quotient $q=\Delta/N$ and checks that the remainder
vanishes. Lean takes the proposed values as literals and evaluates
the integral formula
\[
 \Delta=-b_2^2b_8-8b_4^3-27b_6^2+9b_2b_4b_6
\]
from the original five coefficients. The two evaluations therefore
reach the discriminant through different polynomial expressions.
They share both the input coefficients and the conventional definitions
of $b_2,b_4,b_6$.

For each model, the closed proposition \texttt{Accepted} requires
positive $N$, the specified upper bound, both invariant values, equality
of the computed discriminant to the proposed integer, its nonvanishing,
the signed identity $\Delta=Nq$, and divisibility of the polynomial
value by $N$. The final conjunct exhibits $q$ as a witness. The rank
and the identifier are carried in the correspondence table
\texttt{rows.csv}. They do not occur as mathematical conclusions of
the row theorem.

\begin{center}
\small
\begin{tabular}{lrrrr}
\toprule
Reported rank & Row numbers & $N\mid\Delta$ & $|q|=1$ & $q<0$ \\
\midrule
3 & 001--101 & 101/101 & 1 & 53 \\
5 & 102--121 & 20/20 & 14 & 13 \\
6 & 122--145 & 24/24 & 12 & 11 \\
\bottomrule
\end{tabular}
\end{center}

For instance, row 102 has coefficients $(0,0,1,-79,342)$,
$c_4=3792$ and $c_6=-295704$. Its discriminant is $-19047851$,
so the recorded positive conductor has signed quotient $-1$.
Row 122 has coefficients $(1,1,0,-2582,48720)$ and
$(c_4,c_6)=(123961,-43023725)$. Here
$31125382452=6\cdot5187563742$. Equality of $|\Delta|$ with $N$
would therefore reject a row satisfying the intended test. Conversely
several positive integers divide this discriminant. Divisibility alone
cannot identify the conductor. No inference of completeness up to the
window endpoint in Paper XX \cite{seriesXX} follows from these tests.

\subsection{The determinant and its sign}

Let $A$ be a basis matrix with columns giving the new vectors in the
old basis. Write $G$ for the original Gram matrix and $H$ for the
new one. The theorem \texttt{gram\_square} takes the identity
$H=A^{\mathsf T}GA$, multiplicativity of the determinant and invariance
under transpose as explicit hypotheses. On the scalar side it takes
associativity, commutativity and $(-x)(-y)=xy$. If
$\det A=d$ or $\det A=-d$, the conclusion follows by
\[
 \det H=(\det A\det G)\det A=(\det A\det A)\det G
       =d^2\det G .
\]
This records both possible orientations. The proof does not divide by
$\det G$, so the algebra remains valid for a degenerate form. To use
the formula for a regulator one must separately prove that the free
rank is correct, the old vectors are a basis modulo torsion, the
entries of $G$ are the normalized heights, and $|\det A|$ equals the
subgroup index. In particular, a known change of coordinates between
two supplied subgroups can yield the ratio of their determinants
while leaving the index of the larger subgroup in the full group open.

\subsection{R04 execution record and rejection tests}

Compilation succeeded for ten named general results and 145 closed
row theorems. The latter report no axiom dependencies. Among the ten
general results, five list only propositional extensionality, four
also list quotient soundness, and the determinant implication lists
none. A second process reads the resulting module and replays its
local logical declarations against the installed imports with Lean's
own kernel. It checks the expected theorem names and the constructor
and recursor information. All 155 named targets were found after
replay. This covers the named declarations under those imports. An
independent kernel and a fresh replay of the entire import graph would
add distinct evidence.

Six separate closed tests exercise the arithmetic decisions. Two
positive controls retain the divisor for row 102 and the factor six
for row 122. Increasing the first divisor by one, reversing the
first discriminant sign, replacing the second quotient by one and
adding one to the second $c_6$ each yield an explicit false-proposition
diagnostic. All four failures have the expected cause. The control
driver requires this diagnostic before treating a nonzero exit as
a successful rejection. A malformed input that fails to parse would
otherwise appear to validate the test.

The supplementary record includes source digests, the compiler identity,
command arguments and both output streams captured together. The row
generator can be rerun against the pinned register and compared with
the archived Lean and CSV files before compilation. This last comparison
matters because a checker can establish every proposition in a shorter
file while silently missing the models omitted by the generator.

\section{Enclosing a subgroup determinant from the points}
\subsection{The height convention}
Let $h(u:v)=\log\max(|u|,|v|)$ for a primitive integer pair and put $x(O)=(1:0)$. We use
\[
     H(P)=\lim_{n\to\infty}4^{-n}h(x(2^nP)).
\]
In the convention $\widehat h=\tfrac12\lim4^{-n}h(x(2^nP))$ this is $2\widehat h$. Our diagonal is $H(P)$ and the off-diagonal pairing is
\[
       \langle P,Q\rangle=
          \tfrac12\{H(P+Q)-H(P)-H(Q)\}.
\]
Thus the formula agrees on the diagonal by the duplication law. As a quadratic height on the free part it gives a positive semidefinite Gram matrix on any list of rational points. Positivity of the determinant then certifies independence. For a general symmetric matrix positive determinant alone would not suffice. Interval tests of positive definiteness \cite{rump} without the prior height theorem would require additional arguments.

Computing the height by local contributions \cite{comp} and comparing the naive and canonical heights globally \cite{silverman90,height} suggest two ways of controlling a truncation. Here the main computation uses a uniform bound derived from two polynomial identities. It also uses a modular device to avoid materializing points with exponentially many digits. Quasi-linear methods \cite{stoll} develop the computational importance of isolating finite-place contributions. We describe exactly the version used in this experiment so that its constants can be checked without an asymptotic estimate.

\subsection{A uniform inequality from two identities}
Homogenizing the duplication formula gives the forms
\begin{align*}
 F(X,Z)&=X^4-b_4X^2Z^2-2b_6XZ^3-b_8Z^4,\\
 G(X,Z)&=4X^3Z+b_2X^2Z^2+2b_4XZ^3+b_6Z^4 .
\end{align*}
For a nonsingular equation these forms have no common projective zero. In the implementation we certify the needed property directly. The map from two homogeneous cubics $(A,B)$ to $AF+BG$ is represented by an eight by eight matrix in ascending powers of $X$. We solve for the two images $X^7$ and $Z^7$ over $\Q$, clear the denominators simultaneously and check every integer coefficient of
\begin{equation}\label{eq:bez}
  A_X F+B_XG=D_0 X^7,\qquad A_Z F+B_ZG=D_0 Z^7,\qquad D_0>0.
\end{equation}
Let $\|F\|_1$ be the sum of absolute values of the coefficients and let $K$ be the maximum of $1,\|F\|_1,\|G\|_1$ and the two sums $\|A_i\|_1+\|B_i\|_1$.
\begin{lemma}
For coprime integers $u,v$ let $M=\max(|u|,|v|)$, $T=\max(|F(u,v)|,|G(u,v)|)$ and $g=\gcd(F(u,v),G(u,v))>0$. Then
\[
                g\mid D_0,\qquad
                K^{-1}\le \frac{T}{gM^4}\le K .
\]
\end{lemma}
\begin{proof}
Both right sides in \eqref{eq:bez} are divisible by $g$, and the two seventh powers are coprime. The larger right side in absolute value is $D_0 M^7$ and the corresponding left side has absolute value at most $KM^3T$. Consequently $T\ge D_0M^4/K$. Divide by $gM^4$ and use $g\le D_0$. The upper bound follows by evaluating each quartic term against $M^4$.
\end{proof}

For example, on 5077a1 we obtain $D_0=5077$ and $K=105754$. In ascending order the coefficient vectors of $(A_Z,B_Z)$ are $(448,0,-48,0)$ and $(-675,140,0,12)$. Here $F=X^4+14X^2Z^2-50XZ^3+49Z^4$ and $G=4X^3Z-28XZ^3+25Z^4$. The coefficient of $Z^7$ is $448\cdot49-675\cdot25=5077$. Testing only this coefficient would miss, for example, an erroneous $X^3$ coefficient in $B_Z$. Both complete identities are archived for every model.

\subsection{A rigorous bound after 52 duplications}
For step $j$ write $\rho_j=T/(gM^4)$ at the preceding primitive pair. Dividing the quartic values by $g$ gives a primitive pair at the next step. It follows by telescoping that
\[
  4^{-n}h(x(2^nP))=h(x(P))+\sum_{j=1}^n4^{-j}\log\rho_j,
 \qquad
 \left|H(P)-4^{-n}h(x(2^nP))\right|
 \le\frac{\log K}{3\cdot4^n}.
\]
Indeed the absolute tail is at most $\log K$ times the sum of a geometric series starting at $4^{-n-1}$. This proof also establishes convergence. At depth 52 the omitted part of each height is below $1.04\cdot10^{-30}$ on every row. Rounding errors are enclosed separately. The maximum coefficient constant in this computation is $1665394849278536253482468969$.

There are two states for each iteration. The finite state retains the primitive pair modulo $D_0^{n+1}$ initially. Given the pair modulo $D_0^{k+1}$, the quartic values determine $g$ as their gcd with $D_0$. Dividing representatives by $g$ gives the correct next pair modulo $D_0^k$ because $g\mid D_0$. This induction avoids reconstructing the large integers. If $D_0=1$ all cancellation factors equal one.

The real state uses 640-bit balls. It evaluates $F,G$ on a common rescaling of the pair. Homogeneity makes the quotient $T/M^4$ invariant under this operation. After each duplication both coordinates are divided by the same positive dyadic midpoint of an enclosing maximum. An exact maximum is unnecessary. A zero-containing denominator would terminate the computation. This distinction is useful in interval arithmetic \cite{moore}, since treating an approximate rescaling as a measured quantity can enlarge both coordinate intervals needlessly. An outward error interval for the geometric tail is added after the last step.

For a list of length $r$ we need $r(r+1)/2$ height calculations, counting the pairwise sums. Each sum is taken exactly on the original equation before any approximation. We form the symmetric interval matrix by polarization and apply the Arb determinant routine. All 46 determinant intervals on $S$ are strictly positive. For the 45 lists $P$ taken from the common register we also multiplied the new determinant by $d^2$ and required both endpoints to be strictly inside the older rational bounds in the local-height table of Paper XIX. All 45 pass. The rank-four experimental tuple has no corresponding old row. This comparison tests the points, normalization and direction of the matrix simultaneously. It shares the mathematical height formula with the earlier computation.

\section{The period of the full real group}
\subsection{Reduction to a real integral}
Set $z=2y+a_1x+a_3$ and $f(x)=4x^3+b_2x^2+2b_4x+b_6$. Then $z^2=f(x)$, the invariant differential is $dx/z$, and the discriminant of $f$ is $16\Delta$. We integrate the absolute differential on the given real curve. Identification with the minimal period uses the identity change of model returned in every global reduction calculation. In a general comparison one must first transport the differential, since a change of scale changes the integral.

We use the positive arithmetic-geometric mean $M(a,b)$. Repeatedly replace $(a,b)$ by $((a+b)/2,\sqrt{ab})$. The smaller increases after ordering, the larger decreases and their difference tends to zero. The integral identity underlying the use of the AGM for elliptic periods \cite{agm} is
\[
 I(a,b)=\int_0^\infty \frac{du}{\sqrt{(u^2+a^2)(u^2+b^2)}}
       =\frac{\pi}{2M(a,b)}.
\]
For completeness, put $v=u-ab/u$. Then $v^2+(a+b)^2=(u^2+a^2)(u^2+b^2)/u^2$ and $\sqrt{v^2+4ab}=u+ab/u$. Thus $I(a,b)$ becomes the integral over the entire real line with parameters $a+b,2\sqrt{ab}$. Evenness and rescaling give $I((a+b)/2,\sqrt{ab})$. Iteration and comparison with the two equal-parameter integrals give the identity. Symmetric elliptic integrals \cite{carlson} offer another route to the same values. Our second implementation keeps the AGM identity and changes the root and interval algorithms.

\subsection{The two signs of the discriminant}
If $\Delta>0$, let $r_0<s_0<t_0$ be the three real roots. The change $x=t_0+u^2$ on the unbounded component gives $I(\sqrt{t_0-r_0},\sqrt{t_0-s_0})$ for one branch. The other branch has the same mass. Translation by a point of the other component preserves the differential and exchanges the components. Hence
\[
           \Omega=\frac{2\pi}{M(\sqrt{t_0-r_0},\sqrt{t_0-s_0})}.
\]
For $\Delta<0$, write the roots as $r_0,a\pm bi$ with $b>0$, let $c=r_0-a$ and put $d=\sqrt{c^2+b^2}$. Here $d$ is a root distance, unrelated to the subgroup index. Vieta's relations give $c=3r_0/2+b_2/8$ and $d^2=f'(r_0)/4$. Substitution $x=r_0+u^2$ produces the one-branch integral
\[
          \int_0^\infty (u^4+2cu^2+d^2)^{-1/2}\,du.
\]
Putting $u=\sqrt d\tan\theta$ gives $d^{-1/2}$ times the integral of $(1-k^2\sin^2(2\theta))^{-1/2}$ on $[0,\pi/2]$, with $k^2=(1-c/d)/2$. Symmetry about $\pi/2$ in the doubled angle reduces this to the ordinary complete integral. Applying the preceding identity and counting the two branches of the single real component yields
\[
            \Omega=\frac{\pi}{M(\sqrt d,\sqrt{(d+c)/2})}.
\]
Both arguments are positive since $d>|c|$. The component convention can thus be tested from the signed discriminant before opening a period file.

\subsection{Independent enclosures with shared identities}
In the first calculation the Arb complex polynomial routine isolates three disjoint roots. We select real roots by their imaginary intervals and the known real count. For negative discriminant the nonreal root in the upper half plane provides $c,d$ directly. The second calculation uses exact signs of $f$ on a dyadic grid of denominator $2^{352}$. In the three-root case we accept rational separators only after four alternating signs have been obtained. Disjointness and the degree then certify uniqueness in each bracket. For one real root, sign isolation and the sign of the discriminant suffice. The second code computes $c,d$ from the real root alone.

The MPFI library \cite{anMPFI} uses MPFR endpoints \cite{anMPFR}. We read back the dyadic input endpoints to test their transfer at 384 bits. After 16 AGM iterations the hull of the two iterates contains the common limit. Equality of the rounded iterates is unnecessary. The final endpoints are rounded outwards by integer arithmetic to 94 decimal places. All 46 resulting intervals have width $10^{-94}$ and lie strictly inside the serialized Arb period intervals. There are 22 positive and 24 negative discriminants. The MPFI code opens the Arb file only after all period computations finish. A second run with the same libraries produced identical output. This is a cross-check of $\Omega$, with no bearing on a Fourier coefficient or the index of the points.

\section{A coefficient calculation that does not assume the order of vanishing}
\label{sec:mellin}
For each selected equation we ask for the coefficient of a prescribed
degree $r$ in $L(E,1+z)$. A routine that substitutes zero for the lower
derivatives because it expects rank $r$ can give a persuasive number while
leaving that substitution untested. We compute the whole vector through
degree $r$, including the constant term. This is particularly useful for
the completed function, whose parity removes certain terms for an exact
reason. It also forces us to account for the change in the other terms
when undoing the completion.

\subsection{The four inputs and the analytic question}
Table~\ref{tab:meinput} fixes the ordered Weierstrass coefficients. The
order of the rows will also be the order of the numerical checks. The
last two examples use the first records at their respective reported
ranks in the conductor-ordered register. Their short identifiers refer
to that register. No average or representative value for an entire
rank stratum can be inferred from this selection.

\begin{table}[htbp]
\centering\small
\caption{Equations selected for the interval computation. The column $r$
specifies the derivative requested. The sign $w$ comes from local data.}
\label{tab:meinput}
\begin{tabular}{@{}lrrlr@{}}
\toprule
Model & $r$ & $N$ & $[a_1,a_2,a_3,a_4,a_6]$ & $w$\\\midrule
5077a1 &3&$5\,077$&$[0,0,1,-7,6]$&$-1$\\
234446a1 &4&$234\,446$&$[1,-1,0,-79,289]$&$+1$\\
NEW-R5-001 &5&$19\,047\,851$&$[0,0,1,-79,342]$&$-1$\\
NEW-R6-001 &6&$5\,187\,563\,742$&$[1,1,0,-2582,48720]$&$+1$\\
\bottomrule
\end{tabular}
\end{table}

For \texttt{5077a1}, the first row represents \(y^2+y=x^3-7x+6\).
Setting \(Y=2y+1\) gives
\[
  Y^2=4(y^2+y)+1=4(x^3-7x+6)+1=4x^3-28x+25.
\]
This is the curve studied by Buhler, Gross and Zagier
\cite{meBGZ}. Their calculation of a triple zero used modularity as a
hypothesis. The semistable modularity theorem of Wiles and the accompanying
Hecke-algebra argument of Taylor and Wiles
\cite{meWiles,meTaylor} make modularity available here. All four equations
are semistable, as the invariant test below shows. The full modularity
theorem \cite{meBCDT} would also permit a change to a curve with additive
reduction, but our elementary check of the local signs would then require
replacement.

Write $A_j=[z^j]L(E,1+z)=L^{(j)}(E,1)/j!$. A certified $A_r\ne0$
implies $\operatorname{ord}_{s=1}L(E,s)\le r$. The reverse inequality
requires exact vanishing of all coefficients of lower degree. There
are other approaches to upper bounds. For example, Bober
\cite{meBober} uses an explicit formula under hypotheses on the zeros.
Our upper bounds below follow from a nonzero Taylor coefficient.
They require no assumption about the location of noncentral zeros.

\subsection{Local integers and a second reconstruction}
To distinguish the Weierstrass coefficients from the Fourier
coefficients, denote the latter by $b(n)$. At a good prime put
$b(p)=p+1-\#E(\mathbb F_p)$. At a prime of multiplicative reduction
use the projective count on the reduced minimal cubic, with the node
included. This gives $+1$ for split and $-1$ for nonsplit reduction.
For these four equations $\gcd(c_4,\Delta)=1$. Every prime of bad
reduction therefore has a unit $c_4$, precluding a further integral
scaling to a smaller discriminant valuation. Reduction is multiplicative
there, so $N=\operatorname{rad}(|\Delta|)$. The real place contributes
$-1$ to the global sign and a prime dividing $N$ contributes $-b(p)$
\cite{meLocal}. The independent formulas to test are
\[
 w=-\prod_{p\mid N}(-b(p)),\qquad
 b(pn)=b(p)b(n)-{\bf1}_{p\mid n,\ p\nmid N}\,p\,b(n/p).
\]
Here the subtracted term is evaluated only when its indicator equals
one. Starting at $b(1)=1$, this recurrence follows by multiplying the
local series by $1-b(p)X+{\bf1}_{p\nmid N}pX^2$.

The main analytic driver calls \texttt{ellan}, \texttt{ellglobalred}
and \texttt{ellrootno} \cite{mePARI}. For an independent reconstruction,
at an odd prime define
\[
 D(x)=(a_1x+a_3)^2+4(x^3+a_2x^2+a_4x+a_6).
\]
The number of solutions in $y$ at $x$ is one plus the Legendre symbol
of $D(x)$, with symbol zero at zero. The point at infinity cancels the
extra unit in the trace formula, leaving the negative of the sum of
these symbols. This argument counts points of the singular cubic as
well. The direct program marks the nonzero squares by squaring the
first $(p-1)/2$ positive integers modulo $p$. It updates the square by
successive odd differences and the cubic by successive differences
through the constant third difference $24$. At $p=2$ it enumerates
the four affine pairs in the original equation. A sieve then selects
one prime divisor of each integer in increasing order for the recurrence.
This calculation uses no special-function routine.

At a good prime Hasse's bound \cite{meHasse} makes both reciprocal roots
of the local polynomial have absolute value $\sqrt p$. Expanding its
reciprocal as the product of two geometric series gives
$|b(p^k)|\le(k+1)p^{k/2}$, including repeated roots. The multiplicative
case has $|b(p^k)|=1$. Multiplication over the prime powers and pairing
each divisor with its complement yield
\begin{equation}\label{eq:mebound}
 |b(n)|\le d(n)\sqrt n\le 2n .
\end{equation}
Although a much more general bound for pure cohomological eigenvalues is
available in Deligne's work \cite{meDeligne}, the elliptic curve bound
suffices. In particular there is an analytic bound on the uncomputed
coefficients, independent of the largest coefficient seen in the sample.

\subsection{Logarithmic Mellin coordinates}
Let $f(\tau)=\sum_{n\ge1}b(n)e^{2\pi i n\tau}$ be the normalized
weight-two newform of $E$. With the conventions of Atkin and Lehner
\cite{meAL} and the weight-two transformation described by Stein
\cite{meStein}, write
\[
 f(-1/(N\tau))=\lambda_N N\tau^2 f(\tau),\qquad w=-\lambda_N.
\]
Set $\alpha=2\pi/\sqrt N$ and $G(u)=e^u f(i e^u/\sqrt N)$.
For $|\Im u|<\pi/2$, the argument of $f$ lies in the upper half-plane.
Substituting $\tau=i e^u/\sqrt N$ in the transformation gives
$G(-u)=wG(u)$. The minus sign from $i^2$ in this substitution explains
why the Fricke eigenvalue itself would give the wrong parity.

Using the usual Mellin correspondence for modular forms
\cite{meDiamond}, for $\Re z>1$ we obtain
\begin{align}
 \int_{\mathbb R}G(u)e^{zu}\,du
 &=\sum_{n\ge1}b(n)\int_0^\infty e^{-\alpha nt}t^z\,dt
   \notag\\
 &=\alpha^{-1-z}\Gamma(1+z)L(E,1+z)=:\Lambda(1+z).
 \label{eq:mecomplete}
\end{align}
Indeed $t=e^u$, and \eqref{eq:mebound} gives absolute convergence
in the indicated range. For $u\to+\infty$ the series for $G(u)$ is
bounded by $2e^u e^{-\alpha e^u}/(1-e^{-\alpha e^u})^2$. Reflection
gives the corresponding decay at $-\infty$. These bounds dominate
every power of $u$ times $e^{zu}$ on compact $z$-sets, so the integral
continues to an entire function of $z$ and we may extract coefficients
under the integral sign. In particular,
\[
 C_j=[z^j]\Lambda(1+z)=\int_{\mathbb R}\frac{u^j}{j!}G(u)\,du
 =\frac{1+w(-1)^j}{j!}\int_0^\infty u^jG(u)\,du .
\]
The identity supplies exact zeros whenever $w(-1)^j=-1$.
These are zeros of the \emph{completed} Taylor expansion.

General methods for evaluating motivic $L$-derivatives are given by
Dokchitser \cite{meDok}, and Rubinstein \cite{meRub} discusses the
choice of weights for evaluating $L$-functions. Booker's Fourier
approach \cite{meBooker} addresses many values along a line. Here the
unknowns are a few moments of the same real function, so it pays to
reuse every Fourier evaluation for all surviving degrees. We use the
whole-line integrand for the quadrature bound and the symmetry for
evaluating only the nonnegative nodes. Applying a whole-line error
estimate directly to a half-line integral without the reflected side
would leave an unaccounted endpoint.

\section{Explicit error bounds for the Taylor coefficients}
\label{sec:meerrors}
\subsection{Quadrature in a strip}
The logarithmic substitution gives the rapid decay exploited by
double-exponential integration \cite{meDouble}. A uniform step can
therefore be effective even when $\alpha$ is small. We give the constants
for our normalization so that a replay need not estimate the error by
taking differences of two meshes.

\begin{proposition}\label{prop:metrap}
Put $H_j(u)=G(u)u^j/j!$. For each integer $j\ge0$ and step $h>0$,
\[
 \left|C_j-h\sum_{k\in\mathbb Z}H_j(kh)\right|
 \le D_h:=\frac{96}{\alpha^2(\exp(2\pi/h)-1)} .
\]
\end{proposition}
\begin{proof}
For $u=x+iv$ with $x\ge0$ and $|v|\le1$, put
$y=\alpha e^x\cos v\ge\alpha e^x/2$. The coefficient majorant gives
\[
 |G(u)|\le2e^x\sum_{n\ge1}ne^{-ny}
 =\frac{2e^x}{4\sinh^2(y/2)}
 \le\frac{8e^{-x}}{\alpha^2}.
\]
Reflection replaces $x$ by $|x|$ in the last bound on the full strip.
For every horizontal line there,
\[
 \int_{\mathbb R}|H_j(x+iv)|\,dx
 \le\frac{16}{\alpha^2}\int_0^\infty
       \frac{(x+1)^j}{j!}e^{-x}\,dx
 \le\frac{16e}{\alpha^2}<\frac{48}{\alpha^2}.
\]
The last step translates the variable by one and extends the resulting
gamma integral down to zero. The strip trapezoid estimate of Trefethen
and Weideman \cite{meTrap} now applies. To see its constant directly,
take the Fourier transform with kernel $e^{-2\pi i\xi x}$. For positive
$\xi$ shift down by $i$, and for negative $\xi$ shift up by $i$. The
vertical segments vanish by the exponential bound above, and the
transform is bounded by $48\alpha^{-2}e^{-2\pi|\xi|}$. Periodizing $H_j$
with period $h$ gives a uniformly convergent series on one period, with
Fourier coefficients $h^{-1}\widehat H_j(m/h)$. Their absolute
summability permits evaluation at zero. The $m=0$ term gives $C_j$
after multiplication by $h$. Summing the two geometric tails over
$m\ne0$ proves the claim.
\end{proof}

The majorant deliberately ignores oscillations in $b(n)$. Any improvement
would need an inequality valid throughout the strip used in the contour
shift. The method of Petras \cite{mePetras} and its implementation in
ball arithmetic by Johansson \cite{meQuad} provide a different way to
control analytic quadrature through local bounds. Our proof uses a
single strip for all nodes, so the output can record one number $D_h$
per curve and mesh.

\subsection{Two finite cutoffs}
Choose a positive parameter $B$ and let $K$ be the first nonnegative
index with $\alpha e^{Kh}>2B$. All the reported examples have $K>0$.
For $0\le k<K$, put
\[
 u_k=kh,\qquad y_k=\alpha e^{u_k},\qquad q_k=e^{-y_k},\qquad
 M_k=\left\lceil B/y_k\right\rceil.
\]
The implementation takes an upper endpoint before rounding the last
quantity up. This can only increase the number of retained terms. It
evaluates $G(u_k)$ by $e^{u_k}q_k$ times the polynomial with coefficients
$b(1),\ldots,b(M_k)$ in ascending degree. The omitted Fourier terms
have modulus at most
\[
 T_k=2e^{u_k}q_k^{M_k+1}
        \frac{1+M_k(1-q_k)}{(1-q_k)^2}.
\]
Indeed differentiating the geometric tail and multiplying by $q_k$
sums $\sum_{n>M_k}nq_k^n$. Let $\nu_0=1$ and $\nu_k=2$ for $k>0$.
For a degree of the correct parity the resulting bound on the moment is
\[
 F_j=h\sum_{k=0}^{K-1}\nu_k\frac{u_k^j}{j!}T_k,
\]
where $0^0=1$. Counting the origin twice would corrupt the constant
coefficient in the even case.

For $k\ge K$ and every $n\ge1$ we have
$e^{-ny_k}\le e^{-B}e^{-ny_k/2}$. Applying the preceding hyperbolic
sine estimate with argument $y_k/2$ gives
$|G(u_k)|\le8\alpha^{-2}e^{-B-u_k}$. Since
$u^j/j!\le2^j e^{u/2}$ for $u\ge0$, the positive and negative omitted
nodes together cost at most
\[
 U_j=\frac{16\cdot 2^j h}{\alpha^2}
       \frac{\exp(-B-Kh/2)}{1-\exp(-h/2)} .
\]
The three errors cover different operations. The infinite mesh
approximates the integral, the finite mesh omits whole nodes, and each
retained node uses a finite Fourier sum. The calculation adds the
symmetric interval of radius $D_h+F_j+U_j$ to the computed ball for
each allowed $C_j$. Arithmetic roundoff is already present in the
computed ball and in the upper endpoints of those three bounds.

\subsection{Removing the completion without dropping terms}
Define the analytic unit
\[
 V(z)=\frac{\alpha^{1+z}}{\Gamma(1+z)}
      =\sum_{k\ge0}v_kz^k.
\]
Its constant term is $\alpha$ and its linear coefficient is
$\alpha(\log\alpha+\gamma)$, with $\gamma$ Euler's constant.
Consequently even when parity gives $C_1=0$, one generally has
$A_1=v_1 C_0$. A computation that also sets $A_1=0$ merely because
$w=1$ would be wrong whenever $v_1 C_0\ne0$. More generally, retaining
all lower coefficients gives
\begin{equation}\label{eq:meundo}
 A_j=\sum_{\ell=0}^j C_\ell v_{j-\ell},\qquad 0\le j\le r .
\end{equation}
There is no neglected analytic remainder in this finite convolution.
The ideal $(z^{r+1})$ is stable under multiplication by a power series
regular at zero. The program computes in the quotient by that ideal,
using the exponential of $z\log\alpha$ and the reciprocal gamma series.
The representation uses Arb's inclusion arithmetic \cite{meArb},
the gamma-function methods discussed by Johansson \cite{meGamma} and
the FLINT real power series interface \cite{meFLINT}.

For a concrete instance the positive sign of the degree-six row gives
\[
 A_6=v_0 C_6+v_2 C_4+v_4 C_2+v_6 C_0 .
\]
Only the first summand would survive if analytic rank six were already
known. In the actual computation the other three terms contribute
interval uncertainty, however small their midpoints. This distinction
allows comparison with a value computed under that rank assumption
without building the assumption into both routes.

\subsection{Numerical evidence and its precision}
For the first calculation we used 160 bits, $h=1/14$ and $B=100$.
For the second we used 224 bits, $h=1/18$ and $B=125$. Thus the
second calculation changed the discretization, the finite Fourier
cutoff and the working precision simultaneously. Table~\ref{tab:mecost}
reports the number $K$ of retained nonnegative lattice points, the
largest Fourier index $M_0$, and the sum of all the polynomial lengths.
A length is counted each time it is used at a node, even though the
integer coefficients are shared. The example of degree six uses
$26\,515\,159$ polynomial terms at 224 bits, all drawn from a single
vector of $1\,432\,887$ integers.

\begin{table}[htbp]
\centering\small
\caption{Work counts. The last column bounds $D_h$ before division by
the completion. The bound applies to each allowed degree.}
\label{tab:mecost}
\begin{tabular}{@{}rrrrrr@{}}
\toprule
$r$ & Bits & $K$ & $M_0$ & $\sum M_k$ & $D_h$ below\\\midrule
3 &160&109&$1\,135$&$16\,497$&$7.75\cdot10^{-35}$\\
3 &224&144&$1\,418$&$26\,294$&$9.42\cdot10^{-46}$\\
4 &160&136&$7\,707$&$111\,845$&$3.58\cdot10^{-33}$\\
4 &224&178&$9\,633$&$178\,334$&$4.35\cdot10^{-44}$\\
5 &160&166&$69\,462$&$1\,007\,676$&$2.91\cdot10^{-31}$\\
5 &224&218&$86\,827$&$1\,606\,795$&$3.54\cdot10^{-42}$\\
6 &160&206&$1\,146\,310$&$16\,628\,411$&$7.92\cdot10^{-29}$\\
6 &224&268&$1\,432\,887$&$26\,515\,159$&$9.63\cdot10^{-40}$\\
\bottomrule
\end{tabular}
\end{table}

The larger run for the last example had $F_6<2.59\cdot10^{-44}$
and $U_6<8.25\cdot10^{-47}$. Its budget for the sixth completed
moment is therefore dominated by $D_h$. Increasing only $M_k$ would
have little effect on this bound. Increasing $1/h$ by one reduces the
dominant term by a factor close to $e^{2\pi}$, at the price of more
lattice evaluations. Once $D_h$ is small compared with the other
contributions, the optimal choice changes. These inequalities diagnose
this particular computation and do not claim uniform optimality.

\begin{table}[htbp]
\centering\small
\caption{Taylor coefficients. The displayed center has absolute error
less than $10^{-18}$. The two right columns bound the radii in the
full records, before rounding the center for display.}
\label{tab:mevals}
\begin{tabular}{@{}rlrr@{}}
\toprule
$r$&$A_r$ (rounded)&160-bit radius below&224-bit radius below\\\midrule
3&$1.731849900119300690$&$5.80\cdot10^{-35}$&$4.35\cdot10^{-46}$\\
4&$8.943847395900889046$&$7.79\cdot10^{-34}$&$7.36\cdot10^{-45}$\\
5&$30.285687553864516828$&$3.58\cdot10^{-32}$&$5.14\cdot10^{-43}$\\
6&$320.781163479690004383$&$7.23\cdot10^{-30}$&$8.57\cdot10^{-41}$\\
\bottomrule
\end{tabular}
\end{table}

The balls from the two meshes intersect in every recorded degree,
including the lower ones. At 224 bits all lower ordinary coefficients
lie in $[-4\cdot10^{-41},4\cdot10^{-41}]$ and their balls contain
zero. The enclosure for $A_r$ is strictly positive in every case.
A useful consequence combines the last observation with the sign
alone. Multiplication by the analytic unit $V$ preserves the order
of a zero. Hence the possible analytic orders from this computation
alone are $\{1,3\}$ for the first curve, $\{0,2,4\}$ for the second,
$\{1,3,5\}$ for the third and $\{0,2,4,6\}$ for the fourth.
The external triple-zero analysis for the first curve gives additional
information \cite{meBGZ}. The same reasoning cannot silently be applied
to the remaining examples.

\subsection{What changes when the conductor window grows?}
There is an elementary way to forecast the number of Fourier terms
for fixed $h$ and $B$. For $2B>\alpha$ the first omitted nonnegative
index for exact arithmetic is
\[
 K=1+\left\lfloor h^{-1}\log(2B/\alpha)\right\rfloor .
\]
If the logarithm divided by $h$ is an integer, the extra unit is
necessary because the omission test is strict. In the same idealized
cutoff calculation, summing the ceilings yields
\[
 \frac{B}{\alpha}\frac{1-e^{-Kh}}{1-e^{-h}}
 \ \le\ \sum_{k=0}^{K-1}M_k\
 <\frac{B}{\alpha}\frac{1-e^{-Kh}}{1-e^{-h}}+K .
\]
The estimate concerns the number of coefficients fed into polynomial
evaluations. It does not count the operations required to produce the
coefficients or the cost of working at a specified bit precision.
For the exact cutoffs, $M_0$ grows on the scale $\sqrt N$ and $K$
on the scale $\log N$. The repeated polynomial lengths have total
order $\sqrt N$ for a fixed mesh.

For instance, the endpoint parameter $N=250\,000\,000\,000$ gives
$\alpha=2\pi/500\,000$. With $B=125$ and $h=1/18$ this yields
$M_0=9\,947\,184$ and $K=303$. These are planning quantities for
the conductor bound. They assert neither that a curve of the desired
rank exists at that endpoint nor that its derivatives were computed.
At the same time $D_h$ is proportional to $N$ at fixed $h$. If the
target is a fixed upper bound $\eta$ on that source of error for
the completed coefficients, one can choose
\[
 h^{-1}\ge\frac{1}{2\pi}\log\left(1+\frac{96}{\eta\alpha^2}\right).
\]
This controls only the discretization. The Fourier truncation,
omitted nodes and multiplication by the series $V$ still have to be
budgeted for the new input. In particular, carrying forward a number
of significant digits from the degree-three row solely on the basis of
the same working precision would have no mathematical justification.

\subsection{Reconstruction and error diagnosis}
For the independent coefficient check the four vectors have lengths
$1\,418$, $9\,633$, $86\,827$ and $1\,432\,887$. Their combined length
is $1\,530\,765$. Each direct vector gave the same SHA-256 digest
as its PARI counterpart when encoded as signed decimal integers without
leading plus signs, separated by commas and terminated by one line feed.
This comparison assumes the digests distinguish the two encodings.
The traces at bad primes outside the respective vectors were computed
separately by summing the Legendre symbols at those primes.

\begin{table}[htbp]
\centering\small
\caption{Independent check of the bad places. The primes and traces in
each row correspond in order. The digest prefix identifies the whole
vector in the machine record.}
\label{tab:medirect}
\begin{tabular}{@{}rllr@{}}
\toprule
$r$&Primes dividing $N$&$b(p)$&SHA-256 prefix\\\midrule
3&$5077$&$-1$&\texttt{52aa7c9ae383}\\
4&$2,117223$&$-1,+1$&\texttt{c56202c3a731}\\
5&$19047851$&$-1$&\texttt{fcfdeca21ee2}\\
6&$2,3,2777,311341$&$-1,-1,+1,-1$&\texttt{1f50739a7326}\\
\bottomrule
\end{tabular}
\end{table}

The analytic run used Python 3.12.16, cypari2 2.2.4 with PARI 2.17.2
and python-flint 0.9.0 with FLINT 3.6.0. The direct check used GNU
C++ 14.2.0. In a fresh working copy of the directory containing
\texttt{mellin.py} and \texttt{direct.cpp}, the commands are
\begin{quote}\small\ttfamily
python mellin.py > mellin.json\\
g++ -O3 -std=c++17 -fopenmp direct.cpp -o direct\\
python direct\_check.py > direct.json
\end{quote}
Assertions must remain enabled. The direct checker consumes the first
JSON file to fix the model, cutoff and target digest. It derives the
integer array from the equation, with conductor obtained from the
factorization of the discriminant. Its compiled counting routine is
restricted to the present size range. Every recurrence result fits a
signed 32-bit integer here by \eqref{eq:mebound}. In the product
$b(p)b(n/p)$ the same bound gives modulus at most $4n$ before subtraction.
The cubic differences use reduction after each addition. Thus no
calculation of $x^3$ in machine integers for a large residue is needed
in the inner loop.

If the digests differ, the first unequal coefficient with index a prime
tests a local count. A discrepancy first appearing at a prime power
tests the Euler factor and whether the prime divides the conductor.
A discrepancy first appearing at a product of coprime indices tests
multiplicativity or ordering. Only after those checks does it make
sense to attribute a disagreement in the analytic value to quadrature
or to the normalization by $r!$. The two meshes share a mathematical
method and interval library. The direct program checks the integer
inputs and signs. It does not integrate the Mellin transform. These
separate scopes are essential when using the coefficients in the
arithmetic quotient.

\section{Extension to the 44 record curves}
\subsection{Local inputs and mesh comparisons}
For each rank-five or rank-six model we ran two further schedules. The triples of working precision, reciprocal step and Fourier threshold were $(128,9,64)$ and $(160,12,84)$. R5/001 and R6/001 also occur in the preceding four-curve calculation. Thus $2\cdot44+2\cdot4=96$ quadrature runs contribute to 46 distinct models. The ordinary-coefficient balls of the two schedules overlap in every degree on each input. We use the 224-bit schedule where available and the 160-bit extension elsewhere. The rule depends only on the input identity. No interval is chosen for being closest to the desired quotient.

Eight of the 46 equations have $\gcd(c_4,\Delta)>1$. They are R5/005, R5/006, R5/008, R5/009, R5/017, R6/002, R6/008 and R6/010. On a minimal model at an additive prime the local factor is one, so $b(p^k)=0$ for $k\ge1$. This preserves \eqref{eq:mebound}. The semistable product for the sign cannot be used there. The 44 larger schedules use PARI's \texttt{ellan}, conductor and root number, with a total of 34,886,473 integers across the 44 longest input vectors, counting each vector once. The largest has length 2,438,339. The independent reconstruction in Table~\ref{tab:medirect} covers four models overall. The other 42 use PARI local input throughout. Thus the rigorous enclosure on those models is conditional on this input. Even for the four models a complete quotient also uses the arithmetic normalization, including the Tamagawa factors.

A separate program recomputed the truncation estimates at 352 bits without importing the integration program. It obtained $\alpha^{-2}$ directly from $N$, used decaying exponentials for the strip denominator, and reindexed the sum for the omitted lattice points. It checked the first omitted node and the Fourier cutoff at every one of the 13,956 retained nonnegative nodes. All 96 scale intervals, 96 strip estimates, 620 Fourier-tail entries and 620 omitted-node entries contain the corresponding new enclosures. The number 620 counts the requested degrees including the constant term, with entries forced to zero by parity retained. This experiment varies the formulas and precision. It still uses the same interval library. It does not recalculate the main polynomial sums.

\subsection{Route A and Route B at controlled precision}
Route A calls \texttt{ellanalyticrank} with the threshold provided explicitly and reads its order and derivative. Route B uses a fresh curve object and calls \texttt{lfun} at $s=1$ with the predetermined derivative order. Its order is fixed by the input list, even if A were to disagree. We reject the comparison if A returns a different order. We divide each derivative by $r!$ once. The same subgroup, measured period convention and finite factors enter the two diagnostic quotients. The first request is 96 bits with threshold $10^{-16}$. For the four intensive checks a second request uses 160 bits and threshold $10^{-25}$. The precision arguments are requests to PARI, whose internal storage can round them to a word boundary. We use separate 192-bit requests for the height pairings and \texttt{ellbsd}. The latter returns the multiplier $\Omega C/t^2$.

\begin{table}[htbp]
\centering\small
\caption{Fresh PARI comparisons. Each discrepancy column is a rounded-up upper bound on the largest observed absolute difference of the two estimates of $A_r$. Times are sums of elapsed seconds for the 96-bit calls, rounded to the nearest millisecond.}
\label{tab:routes2}
\begin{tabular}{@{}rrrrrr@{}}
\toprule
$r$&Rows at 96 bits&96 bits&160 bits, one row&Time A&Time B\\\midrule
3&1&$9.54\cdot10^{-28}$&$1.01\cdot10^{-48}$&0.005&0.002\\
4&1&$1.04\cdot10^{-26}$&$4.62\cdot10^{-47}$&0.026&0.031\\
5&20&$1.62\cdot10^{-25}$&$1.94\cdot10^{-46}$&10.117&12.454\\
6&24&$2.02\cdot10^{-24}$&$6.41\cdot10^{-45}$&102.553&108.027\\\bottomrule
\end{tabular}
\end{table}
The calls ran in four partitions. Summing their individual timers does not measure wall-clock time of a serial benchmark. The table also confounds the two changes of precision and threshold at 160 bits. In particular it does not estimate their separate effects. The two PARI paths use much common infrastructure, a familiar limitation of comparisons between different implementations \cite{knight}. Their difference is a useful diagnostic, with no automatic implication for the common error.

\subsection{An error bound that can reveal common error}
For a printed decimal $a$ and a certified interval $I=[L,U]$ for $A_r$, an absolute error bound on that printed estimate is $\max(|a-L|,|a-U|)$. We evaluate the expression with outward rounding. Comparing two such upper bounds is informative when one estimate is far outside a narrow interval. If both estimates lie in a broad interval, their ordering conveys little about which one is more accurate. Table~\ref{tab:compare2} gives conservative bounds from the final records. We use the more precise PARI run on each of the four detailed inputs.

\begin{table}[htbp]
\centering\small
\caption{Upper bounds from the serialized intervals. The first two columns of errors concern $A_r$, the last concerns the enlarged subgroup. Bounds are conditional on the stated arithmetic and analytic inputs.}
\label{tab:compare2}
\begin{tabular}{@{}rrrrr@{}}
\toprule
$r$&Rows&$|A_{\rm PARI,A}-A_r|$&$|A_{\rm PARI,B}-A_r|$&$|Q_S-1|$\\\midrule
3&1&$7.12\cdot10^{-46}$&$7.11\cdot10^{-46}$&$1.91\cdot10^{-30}$\\
4&1&$1.01\cdot10^{-44}$&$9.96\cdot10^{-45}$&$7.15\cdot10^{-30}$\\
5&20&$2.69\cdot10^{-25}$&$1.21\cdot10^{-25}$&$3.05\cdot10^{-27}$\\
6&24&$1.30\cdot10^{-23}$&$1.17\cdot10^{-23}$&$4.92\cdot10^{-26}$\\\bottomrule
\end{tabular}
\end{table}

For intervals $[A_-,A_+]$, $[\Omega_-,\Omega_+]$ and $[R_-,R_+]$ with strictly positive lower endpoints, the corresponding containment for the quotient is
\begin{equation}\label{eq:enclose}
     Q_S\in\left[
      \frac{A_-t^2}{\Omega_+ C R_+},
      \frac{A_+t^2}{\Omega_- C R_-}
     \right].
\end{equation}
The extrema follow from monotonicity on the positive orthant. This argument uses no statistical independence assumption and remains valid if the errors are correlated. The test fails if a denominator ball meets zero. To reconstruct $Q_P$, divide both endpoints by the exact integer $d^2$. In this experiment the resulting input interval contains one on exactly the 30 rows with $d=1$. The other 16 intervals exclude one before the change of generators. After the change, all 46 intervals contain one and are contained in $(1-5\cdot10^{-26},1+5\cdot10^{-26})$. This tighter observed bound was calculated after the run. The fixed numerical rejection criterion in the driver was $10^{-20}$ together with containment.

There are two distinct uses of inclusion here. Excluding zero from $A_r$ excludes an analytic order greater than $r$. Including zero in every lower ball allows, but does not establish, simultaneous vanishing. Similarly, the interval in \eqref{eq:enclose} may contain a unique integer, yet the calculated real number has not been proved integral. Its certification as a group order would require the full leading-term formula and a full regulator. Neither condition is a consequence of the width of the interval.

\section{Methods for replaying the evidence}
\subsection{Which records are authoritative?}
Paper I \cite{seriesI} asks what statement a checker accepted. For the present application the analogous question is which ordered list a determinant refers to. We identify an equation by its source ID, verify the five signed coefficients and the discriminant, and then bind the ordered input and output point arrays. The conductor alone is inadequate as a key. Matching just the curve is also inadequate for carrying an index from one list to another. The source archives and the new products have separate manifests. The supplement preserves the exact R03 input archive, the height supplement of Paper XIX and the Paper XX R08 supplement with its nested R07 source.

For XIX the manifest contains 307 entries. Its verification routine checked 547 point equations and the archived rank and determinant comparisons. The separate transformation and model exports also succeeded. The R04 run checked the archived SageMath outputs without rerunning SageMath. For XX the nine entries in the R08 supplement and the 36 entries in its R07 source were checked. The portable reconstruction reproduced 15 data files byte for byte. A separate Lean run checked all 18 finite statements. For the reference text of XX we used the archived PDF matching its supplied hash. A standalone file with a different digest has the same text, link records and rendered pixels under the comparison documented in the supplement. Display equivalence alone was insufficient for choosing the reference.

\subsection{Schema and joining rules}
The common representation uses UTF-8. Each line of a JSON Lines file is a complete object. The CSV is a projection of the consensus array with one header, decimal text for balls and quoted fields for arrays and embedded commas. A plus/minus radius is an absolute radius on the displayed midpoint. The exact endpoints of such a serialized ball can be parsed as rationals, retaining the power of ten. In the following schema, an ID must be unique within each stage.
\begin{center}\small
\begin{tabularx}{\linewidth}{@{}p{.25\linewidth}X@{}}
\toprule
Record&Required interpretation\\\midrule
\texttt{routes*.jsonl}&\texttt{a} is an ordered integer array of length five. The two point arrays have shape $r\times2$ with rational strings. \texttt{D} is an $r\times r$ integer matrix. Its columns represent the original points. \texttt{runs} records bits, threshold, order, estimates, quotients and times.\\
\texttt{rank.jsonl}&Expected rank label, returned lower and upper bounds, field $s$, returned rational points and the equality test. This output never replaces a bound by the expectation.\\
\texttt{cert.jsonl}&Integer $c_4,c_6,\Delta$, rational $j$, Boolean cut, period, both determinants, two cubic identities, ball matrix entries and the projective saturation records.\\
\texttt{extra.jsonl}&Five primes, each with its sequence of effective auxiliary reductions, group orders, sizes of the set of multiples, remaining bases and final dimension.\\
\texttt{arb*.jsonl}&Label, equation, order, $N$, root sign, coefficient count and digest, cutoffs, separate error terms, completed and ordinary coefficient balls and zero-containment flags.\\
\texttt{consensus.csv}&Joined arithmetic, precision, error, transformation and interval fields. The file \texttt{consensus.json} records these values using typed numbers and Booleans.\\\bottomrule
\end{tabularx}
\end{center}
The six JSON Schema files in \texttt{schemas/} describe the saved formats. An array schema covers the 46-row consensus. The five others apply to individual JSON Lines objects. A structural test is followed by cross-file checks of dimensions, ID sets and exact mathematical relations. An initial export converted an already printed Taylor ball to a new decimal ball. Outward rounding then widened its printed radius a second time. The final export copies the original Taylor string exactly. We reconstructed \eqref{eq:enclose} with rational endpoints, checked containment in each printed quotient, and verified every error bound in Tables~\ref{tab:routes2} and~\ref{tab:compare2} against the saved estimates. This test protects the transition from working precision to an independently readable record.

The four higher-precision analytic traces reside in \texttt{mellin/mellin.json}. The independent signs, prime counts and vector digests are in \texttt{mellin/direct.json}. Use \texttt{periods/results.json} for the MPFI endpoints. The filenames in this table are relative to \texttt{records/} unless a separate directory is given.

\subsection{Order of execution and negative controls}
The end-to-end procedure is given here in pseudocode. The supplement includes reproduction commands and the associated toolchain requirements.
\begin{quote}\small
\begin{verbatim}
verify hashes and expected inventories in a fresh copy
rebuild the historical tables and the 145-row register map
join exact equations and check all collision groups
for each of the 46 fixed IDs:
    check the conductor, model change, torsion and finite factors
    get candidate S and D from the supplied list P
    verify all equations, all columns and the exact index
    record descent bounds without changing the input order r
    enclose Omega and the Gram determinant of S
    test S at 2, 3, 5, 7 and 11 and save the remaining bases
    compute the two PARI estimates with the prescribed tolerances
    integrate on both meshes and test every lower coefficient
verify independent integer traces on the four designated inputs
require interval overlap and reproduce the truncation budgets
join by ID and check the signed invariants before computing Q
reconstruct both quotients, compare the CSV and JSON
write failures with the original data intact
\end{verbatim}
\end{quote}
The final standard-library validator uses permutation determinants and the chord law on $z^2=f(x)$ in place of the original long-coordinate formulas. It checked the 251 exact column relations and recounted 142 finite reductions by quadratic characters. Changing the index, one rank bound, the sign of a matrix row or the period interval of the rank-four control caused rejection in all four trials. The sign mutation is especially useful. It preserves the absolute determinant and would pass a verifier that checked only \eqref{eq:index} numerically. This is a targeted mutation test in the sense of \cite{demillo,jia}. Equivalence under a simultaneous permutation of columns and input points supplies a separate example of a relation suitable for metamorphic testing \cite{metamorphic}. We do not count that proposed perturbation as an executed control.

\subsection{What each tool can certify}
The Lean validation boundary \cite{krValidate} requires a separate reference for the expected proposition as well as a kernel acceptance record. For an independent release check one should compare the closed binder types, universe parameters, imported constants and axiom closure of the submitted declaration against that reference. An implementation can use Comparator to compare the approved statement with the candidate, then require the selected kernel replays to agree. The older \texttt{lean4checker} workflow \cite{krReplay} and the built-in facilities of the 4.35.0 release \cite{krRelease} belong to different versioned environments. Neither name alone establishes checker independence. SafeVerify \cite{krSafe} checks compiled submissions against target declarations and enforces its standard-axiom policy. QED\_LEAF \cite{krQED} distinguishes failure from an inconclusive result. In either case, a reviewer should withhold approval until the required evidence is complete and passes the checks. In particular, the admissible dependency list here excludes \texttt{sorryAx}, custom axioms and compiler-trust shortcuts. A tactic is acceptable only through its kernel-checked output under the recorded imports.

The R04 run used the Lean 4.20.0 kernel twice and omitted these external checks. A separate implementation such as Lean4Lean \cite{krL4L} would require its own compatibility test and export. An additional Mathlib formulation should connect \texttt{Scale} to actual Weierstrass isomorphisms, build the conductor inequality from local reduction facts, and discharge the determinant hypotheses in \texttt{gram\_square}. Accepting a hypothesis as part of an implication is not a proof of that hypothesis.

On the arithmetic side, a SageMath replay \cite{sage} should read the point lists as rationals on the same model and compare saturation prime by prime. A Magma implementation \cite{magma} may return a different basis. In that event verify both integral transitions or calculate the two indices in a common overgroup. Comparing printed coordinates would reject equivalent bases. Database fields require the same control of model, differential and normalization. An exact-real calculation using Calcium \cite{anCalcium} can check algebraic root or radical identities separately from the enclosure of a transcendental integral. An undecided equality in such a calculation must remain unresolved.

\paragraph{A separate exact check of the algebraic inputs.}
We reconstructed all the real roots in FLINT's algebraic number implementation and transferred them to the real Calcium context. Each root had to lie in its corresponding dyadic MPFI bracket and satisfy the cubic by exact evaluation. All $22\cdot3+24=90$ root tests passed. Write $X,Y$ for the first and second arguments of the AGM. We required $X>Y>0$ and $4X^2Y^2=f'(t_0)$ in the three-root case. With one real root the tests were $4X^4=f'(r_0)$ and $2Y^2-X^2=c$ together with the same ordering. All 24 conjugate-pair factorizations reproduced the three nonleading coefficients. The $22\cdot2+24\cdot3=116$ radical checks include the intermediate root distance. Each required strict positivity and exact equality upon squaring. Every required predicate returned true. The false control $0=2$ returned false. No unknown result was accepted. This checks the algebraic inputs of the two period routines, leaving the transcendental AGM limit to the interval calculations. The algebraic code shares FLINT with the Arb computation.

\begin{table}[htbp]
\centering\small
\caption{Evidence for the inputs and operations checked in R04.}
\begin{tabularx}{\linewidth}{@{}p{.27\linewidth}p{.16\linewidth}X@{}}
\toprule
Check&Status&Scope\\\midrule
R03 replay&Passed&Seven stored outputs matched. No new parse of the 50 raw catalogue files.\\
Register join&Passed&101 repetitions and 44 additions. The ceiling is inclusive.\\
Lean 4.20.0&Passed&155 targets including 145 row identities. The local replay used the same kernel.\\
Point and index tests&Passed&46 transitions, including 16 proper enlargements and 30 unimodular changes.\\
PARI rank bounds&Matched&46 equal pairs of returned bounds, separate from the formal proof.\\
Local reductions&Passed&230 enlarged-span tests at the five indicated primes.\\
Periods and heights&Passed&46 MPFI comparisons and 45 earlier determinant comparisons.\\
Mellin bounds&Passed&96 meshes. Four independent input reconstructions. Other local inputs are shared.\\
SageMath&Archived&The R04 record covers only the original tuples.\\
Other kernel gates&Not run&R04 omitted Comparator, SafeVerify, QED\_LEAF and separate kernel checks.\\
Magma&Not run&R04 recorded no Magma descent or saturation output.\\
Full basis and BSD&Open in R04&Section~\ref{sec:integrate} revisits generation. The analytic and leading-term questions remain open.\\\bottomrule
\end{tabularx}
\end{table}

\paragraph{Scope of the R04 reference check.}
The CREMONA reference check passed all 50 reference cases. The archived R04 decision records no conformance test of the manuscript and its accompanying evidence. A successful run on reference cases alone cannot establish such conformance.

\section{Replication on the 46 tuples and two proof modules}
\label{sec:replication}
The replication of 27 December 2026 separates two questions. Does a new computation on the same ordered input give the same output? Does another program, with different algorithmic choices, support the same interpretation? The first question is answered by regenerating the R04 records. The second requires specifying which components the programs share.

\subsection{Record comparison and precision}
We regenerated both PARI routes, the local tests, the rank records, the real periods, the determinant and coefficient enclosures, and the final table from a working copy. The final JSON and CSV consensus tables matched exactly. The route files record the elapsed time of each call. Removing just those two timing fields per run gave equality of all other fields. In the period and Calcium records the changed hashes of the input files were verified against the regenerated bytes before comparing the remaining fields. Treating those changes as numerical disagreement would conflate provenance with a change in a bound.

The regenerated intervals for all 46 enlarged tuples contain one. The fourth degree is represented by a control with index three. It contributes the fifteenth occurrence of index three in the table below. Fourteen occur among the 44 higher-rank inputs. The index-five case is a rank-six example. The two counts therefore refer to different populations.

\begin{center}
\begin{tabular}{@{}lrrrrrr@{}}
\toprule
Rank&Models&$d=1$&$d=3$&$d=5$&Rank agrees&$[S^{\rm sat}:S]=1$\\
\midrule
3&1&1&0&0&1&1\\
4&1&0&1&0&1&1\\
5&20&15&5&0&20&20\\
6&24&14&9&1&24&24\\
\midrule
Total&46&30&15&1&46&46\\
\bottomrule
\end{tabular}
\end{center}
Here $d$ is the index of the input span in the enlarged span. The last two columns are reports from the SageMath computations described below. They do not use a predicted value of the analytic quotient.

\subsection{SageMath and the scope of saturation}
For each row we constructed the curve over $\mathbf Q$ from its five coefficients and coerced both ordered point lists from exact rational coordinates. The checks compared the conductor, signed discriminant, $c_4,c_6,j$, torsion order, product of Tamagawa numbers and root number. They also checked global minimality and evaluated every column of $P=SD$ in the group law. The 46 models passed every comparison. In a fresh arithmetic process we also checked $c_4^3-c_6^2=1728\Delta$, $N\mid\Delta$ and $j=c_4^3/\Delta$ as exact identities.

The runtime was SageMath 9.5 with the eclib package dated 25 June 2021. Its version matters for the algorithm name. The first invocation requested \texttt{mwrank}, which this runtime did not recognize for 45 rows. A single immediate answer did not establish a successful batch. We repeated every case in another process using \texttt{rank(proof=True, algorithm='mwrank\_lib')}. The 46 returned algebraic ranks agree with the register. These are software results with the proof flag enabled. The logs do not contain separately checkable descent certificates for every rank.

On $P$ and $S$ we called \texttt{saturation} with \texttt{max\_prime=11}. The returned indices were $d$ and one, respectively, in every row. A third process called \texttt{saturation(S)} with the default upper limit. SageMath uses eclib to determine a bound on the primes requiring examination \cite{sage}. The reported index was one throughout. The returned affine points even agree in their original order after exact rational conversion. This provides computational support for full generation under the rank and saturation routines. The finite witnesses in the R05-A1 supplement stop at eleven. Section~\ref{sec:integrate} compares those witnesses with the later bound and identifies the one missing test.

For the height calculation, \texttt{regulator\_of\_points} at 168 bits agreed with the stored PARI determinant within $2\times10^{-44}$ in absolute value on every row. The comparison threshold in the runner was $10^{-25}$. The smaller number is the observed maximum rounded upwards. Heights and several local quantities may use common PARI code. This comparison checks the data conversion and convention. The interval bounds come from the separate enclosure computation.

\subsection{Formal checks and outstanding comparisons}
The 4.20.0 reproduction regenerated the arithmetic rows, and the additional build used the original \texttt{Scaling} and \texttt{Rows} sources under Lean 4.35.0. Ten algebraic targets and 145 closed row targets were selected by their names. The default checker, paranoid checker, Lean4Lean, nanoda, con-leche and con-ron each accepted the two solution exports. The row count is the source register size. It does not increase the numerical sample from 46 to 145.

SafeVerify at \texttt{b291b588}, with the 4.35.0 adaptation, accepted both compiled pairs. The patch changes how the axiom inventory is retrieved. Both checks used the original proof sources. The challenge declarations were derived by replacing proof bodies with holes, so a common error in the target would require separate mathematical review. At QED\_LEAF revision \texttt{a37b0390}, the two Lean 4.35.0 standalone profiles for the ten and 145 targets returned \texttt{passed} with assurance \texttt{unsigned-local}. Both initial attempts reached their time limits. We retained those outcomes and ran the checks again with longer limits. Neither certificate represents external approval of the specification.

When we supplied the unproved challenges as solutions, the ordinary kernel accepted them while nanoda, Comparator and the adapted SafeVerify identified \texttt{sorryAx} and refused them. The Comparator runs on the proof-bearing solutions completed the declaration and axiom checks before reaching the sandboxed checker invocation. The host refused to create the required namespace. Direct kernel checks of the same extended exports succeeded, while Comparator remains blocked. No local Magma executable was available. The public calculator returned an offline response to a test using only the public equation with conductor 5077. No private point lists were submitted. The Magma comparison remains open.

\section{From the recorded tuples to full indices}\label{sec:integrate}
The two tuples on R6/001 in Section 1 generate different subgroups. Which of the two is the full free group? The determinant ratio alone cannot settle this. A comparison with the height and reduction certificates in Paper XXXV \cite{seriesXXXV} settles the question for these tuples, subject to the rank and arithmetic inputs stated there. We now identify the exact inputs of that comparison. The 186 rank-two models studied separately in Paper XXXV do not enter any count below.

\subsection{A certificate for an ordered pair of lists}
Let $M$ be the free group in Section 7. A list is interpreted in the indicated order, with signs fixed. We first check its points on the specified integral equation. The condition $P=SD$ then requires one equality of rational points per column of $D$. This is stronger than comparing two regulator intervals. For example, reversing the sign of a column of $D$ leaves $|\det D|$ unchanged.

\begin{proposition}[Recovering the index of the supplied list]\label{prop:join}
Let $S$ have rank $r=\operatorname{rank} M$ and let $P=SD$ with $d=|\det D|>0$. Suppose every nonzero vector of $M$ has canonical height at least $h_0>0$, that $R_S\le U$, and that $h_0^r\le\Gamma_r R_M$. Put
\[
  B=\left\lfloor\sqrt{\Gamma_r U/h_0^r}\right\rfloor .
\]
If $S/pS\to M/pM$ is injective for every prime $p\le B$, then
\[
 [M:P]=d,\qquad R_M=R_S=R_P/d^2,\qquad Q_M=Q_S=d^2 Q_P .
\]
Conversely, under the same rank and inclusion hypotheses, $[M:P]=d$ implies injectivity for every prime.
\end{proposition}
\begin{proof}
Write $b=[M:S]$. Multiplicativity gives $[M:P]=bd$. Since $R_S=b^2 R_M$, the height inequality gives $b^2\le\Gamma_r U/h_0^r$. The kernel at $p$ is canonically isomorphic to $(M/S)[p]$. Indeed the class of $x$ with $px\in S$ maps to $px$ modulo $pS$. Torsion-freeness of $M$ makes this map injective, and the definition of the kernel gives surjectivity. If $b>1$, any prime divisor of $b$ would therefore contradict one of the required injections. Thus $b=1$, and \eqref{eq:index} supplies both normalizations. Conversely $bd=d$ forces $b=1$.
\end{proof}
The proposition combines the change of generators in Section 7 with Theorems 3 and 4 of \cite{seriesXXXV}. A successful local test suffices to certify the relevant injection. Failure of one chosen set of reduction sites to detect a vector would leave the test inconclusive.

\subsection{Which tests are still needed?}
We matched the four route files of \cite{seriesIIA} with the certificate and projection files of \cite{seriesXXXV}. Appendix~\ref{ap:schedule} lists the thresholds and necessary local tests. The join uses model identifiers, ordered coefficients, signed discriminants, ranks and the ordered point columns behind the two archives. One control, $234446\mathrm{a}1$, comes from the earlier Atlas and the explicit rank-four input in the route driver. It has no row in the 145-row formal register. This exception is recorded in the comparison table.

\begin{center}
\small
\begin{tabular}{@{}lrrrrr@{}}
\toprule
Rank & Models & Columns & $d=1$ & $d=3$ & $d=5$ \\
\midrule
3 & 1 & 3 & 1 & 0 & 0 \\
4 & 1 & 4 & 0 & 1 & 0 \\
5 & 20 & 100 & 15 & 5 & 0 \\
6 & 24 & 144 & 14 & 9 & 1 \\
\midrule
Total & 46 & 251 & 30 & 15 & 1 \\
\bottomrule
\end{tabular}
\end{center}
All 502 point entries lie on their stated equations. All 251 signed column identities hold. For R6/018, both a transpose and a first-column sign change fail the point comparison despite preserving the absolute determinant. The rounded regulator pairs in Appendix B agree with their interval endpoints at the printed precision.

For ranks three through six the values of $\Gamma_r$ used in \cite{seriesXXXV} are $2,4,8,64/3$, respectively. The program recomputes each threshold from the archived height terms and regulator upper endpoint using rational arithmetic. For a positive fraction $a/b$, taking the integer square root of $\lfloor a/b\rfloor$ avoids rounding across an integer threshold.

\begin{center}
\small
\begin{tabular}{@{}lrrrrrrr@{}}
\toprule
$B$ & 1 & 2 & 3--4 & 8--9 & 12 & 14 & Total \\
\midrule
Models & 21 & 15 & 6 & 2 & 1 & 1 & 46 \\
Required model--prime pairs & 0 & 15 & 12 & 8 & 5 & 6 & 46 \\
\bottomrule
\end{tabular}
\end{center}
Thus 21 models require no local exclusion once the height bound is known. For the others, the primes $2,3,5,7,11,13$ occur in $25,10,4,4,2,1$ rows, respectively. The five-prime table of Section 8 covers 45 of these 46 required pairs. At $p=11$ the records for R5/007 and R6/004 use the same ordered reduction sites and group orders in both archives. Counting them twice would overstate the evidence. Only R6/004, with $B=14$, requires a prime beyond eleven. The trace at thirteen in \cite{seriesXXXV} ends with no surviving projective class.

\paragraph{Two different indices.}
On R6/018 the bound $B=2$ controls $[M:S]$ while $[S:P]=5$. On R6/004 the relative index is already one, yet the bound on $[M:S]$ is fourteen. These examples explain why a small determinant of the transition cannot replace the height calculation. Applying Proposition~\ref{prop:join} with the cited certificates gives the distribution of $[M:P]$ in the table above. The rank-four row with index three refers only to the specific exploratory list of Section 7.

\subsection{What survives a change of observation?}
For an integer matrix $A$ on the coordinates of $S$, let $c(A)$ be the positive gcd of all maximal nonzero minors, with the size fixed by its rank. Since $D$ is nonsingular over $\Q$, the images of $A$ and $AD$ have the same rational span. Their indices in its intersection with the ambient integer lattice are $c(A)$ and $c(AD)$ by Smith normal form. Hence
\[
       [A\Z^r:AD\Z^r]=c(AD)/c(A).
\]
On the 16 proper enlargements all 254 choices of three coordinate rows give projected index one. The remaining 431 coordinate triples concern inputs of index one already. A projection chosen for the particular subgroup retains the index on each of the 46 rows. For the 44 rows of ranks five and six the joint map $(u,v)\mapsto(u+v,u-v)$, with one zero coordinate appended in rank five, is injective. Subtracting and adding its two components recovers twice each block. Thus the image quotient retains $d$, even though the six-dimensional determinant has absolute value eight. A comparison of the seven nonempty choices of three observation blocks in \cite{seriesXXXV} checks 308 projected indices. These are algebraic statements about the fixed observations. They do not predict performance on outside laboratory measurements.

\paragraph{Reproduction and limits.}
The R06 supplement supplies \texttt{crosswalk.py}, the 46-row \texttt{crosswalk.csv}, and the input hashes in \texttt{crosswalk.json}. The two input archives are preserved unchanged. The comparison checks consistency of the indicated records, including 2,731 listed height terms. It takes the rank computations, completeness of the height searches and local exclusion certificates from the cited studies. It does not repeat the analytic integration, descent or formal proof builds. The equality $Q_M=Q_S$ removes a regulator ambiguity. Containment of one in an interval still gives neither equality to one nor exact vanishing of all lower coefficients.

\section{Conclusion}
An explicit change of generators explains every factor of nine or twenty-five in the 15 proper enlargements among the 44 higher-rank models. The rank-four control supplies one further index-three case. All 16 proper inclusions were invisible to saturation tests at two. The comparison with Paper XXXV links the enlarged lists to full-group certificates on precisely these 46 curves. It also identifies a single required test outside the earlier prime range. We make no extrapolation from this selection to other Atlas models. The interval evidence for Taylor coefficients remains subject to the local inputs and lower-vanishing qualifications of Sections 12--14.

\section*{Declarations}
\authorinfo
\paragraph{Version history.} These identifiers distinguish the present working paper and its accompanying proofs and code from the earlier edition.
\begin{center}
\begin{tabular}{@{}ll@{}}
R06 (this version) & \href{https://doi.org/10.5281/zenodo.25893040}{\texttt{10.5281/zenodo.25893040}}\\
R05-A1 (earlier edition) & \href{https://doi.org/10.5281/zenodo.25699273}{\texttt{10.5281/zenodo.25699273}}\\
R03 (earlier edition) & \href{https://doi.org/10.5281/zenodo.25303922}{\texttt{10.5281/zenodo.25303922}}\\
All versions & \href{https://doi.org/10.5281/zenodo.25303921}{\texttt{10.5281/zenodo.25303921}}
\end{tabular}
\end{center}
\paragraph{Data and code availability.} The R06 supplement includes the signed comparison, model table and reproducible test instructions. The register, numerical evidence and Lean sources are available in the original R05-A1 supplement \cite{seriesIIA}. The second input is \texttt{ESM\_2.zip} in \cite{seriesXXXV}. Both original deposits remain separately citable and retain their own terms.
\newpage\paragraph{Use of AI.} OpenAI ChatGPT and Codex assisted with drafting, literature searches, program construction and testing, numerical comparisons and formal proofs. The R06 comparison, program and editorial revisions also used OpenAI assistance. These checks do not constitute independent human peer review.
\licenseinfo
\appendix

\section{Signed invariants of the higher-rank inputs}\label{ap:inv}
The triple of integer columns after $N$ determines the exact rational $j=c_4^3/\Delta$. The final column is the verified relative index. A star marks a failed discriminant cut. All rows pass the $c_4$ cut. Point orders, individual $j$ fractions and all the matrices accompany the machine-readable register.

{\small\setlength{\tabcolsep}{4pt}
\begin{longtable}{@{}lrrrrr@{}}
\toprule ID&$N$&$c_4$&$c_6$&$\Delta$&$d$\\\midrule\endhead
\bottomrule\endfoot
R5/001 & $19047851$ & $3792$ & $-295704$ & $-19047851$ & $1$\\
R5/002 & $20384311$ & $1057$ & $-190801$ & $-20384311$ & $1$\\
R5/003 & $22966597$ & $11856$ & $-1275480$ & $22966597$ & $3$\\
R5/004 & $34672310$ & $19929$ & $-2917917$ & $-346723100$ & $1$\\
R5/005 & $37396136$ & $25536$ & $-3818880$ & $1196676352$ & $3$\\
R5/006 & $48012824$ & $30016$ & $-5449600$ & $-1536410368$ & $1$\\
R5/007 & $53149343$ & $53616$ & $-11254680$ & $15891653557$ & $1$\\
R5/008 & $53155881$ & $97776$ & $-30936600$ & $-12916879083$ & $3$\\
R5/009 & $54285434$ & $59241$ & $-14096565$ & $5319972532$ & $1$\\
R5/010 & $55726757$ & $4816$ & $-124120$ & $55726757$ & $1$\\
R5/011 & $59754491$ & $6672$ & $-632664$ & $-59754491$ & $1$\\
R5/012 & $64921931$ & $8112$ & $-803736$ & $-64921931$ & $3$\\
R5/013 & $67445803$ & $1456$ & $-345880$ & $-67445803$ & $1$\\
R5/014 & $74129723$ & $14448$ & $-1773144$ & $-74129723$ & $1$\\
R5/015 & $84602123$ & $21936$ & $-3271320$ & $-84602123$ & $3$\\
R5/016 & $89284469$ & $5392$ & $-49816$ & $89284469$ & $1$\\
R5/017 & $100365803$ & $4656$ & $-523800$ & $-100365803$ & $1$\\
R5/018 & $117138251$ & $3952$ & $-513944$ & $-117138251$ & $1$\\
R5/019 & $161759189$ & $6832$ & $-198424$ & $161759189$ & $1$\\
R5/020 & $171637883$ & $1776$ & $-549720$ & $-171637883$ & $1$\\
\midrule
R6/001 & $5187563742$ & $123961$ & $-43023725$ & $31125382452$ & $3$\\
R6/002 & $5258110041$ & $339696$ & $-203486040$ & $-1277720739963$ & $3$\\
R6/003 & $5739520802$ & $111657$ & $-37043541$ & $11479041604$ & $3$\\
R6/004 & $6601024978$ & $779961$ & $-687300525$ & $1214588595952$ & $1$\\
R6/005$^*$ & $6663562874$ & $3031041$ & $-5241135105$ & $218351628255232$ & $3$\\
R6/006 & $6822208199$ & $442897$ & $-294730201$ & $6822208199$ & $3$\\
R6/007 & $6895251302$ & $71337$ & $-18417429$ & $13790502604$ & $3$\\
R6/008$^*$ & $7208218544$ & $475536$ & $-264703680$ & $21682321380352$ & $1$\\
R6/009 & $7647224363$ & $13296$ & $-3945240$ & $-7647224363$ & $1$\\
R6/010$^*$ & $7678092404$ & $15001392$ & $-58101070176$ & $118826158044304$ & $3$\\
R6/011 & $8072781371$ & $18192$ & $-4468824$ & $-8072781371$ & $1$\\
R6/012 & $8796007189$ & $42672$ & $-7905816$ & $8796007189$ & $3$\\
R6/013 & $9578159194$ & $40521$ & $-9981765$ & $-19156318388$ & $1$\\
R6/014 & $9694585723$ & $18736$ & $-4830040$ & $-9694585723$ & $1$\\
R6/015 & $10296725093$ & $17841$ & $-4844745$ & $-10296725093$ & $1$\\
R6/016 & $10882623866$ & $34041$ & $1354995$ & $21765247732$ & $1$\\
R6/017 & $11080913666$ & $37641$ & $-3877605$ & $22161827332$ & $3$\\
R6/018 & $11994046523$ & $223536$ & $-105784920$ & $-11994046523$ & $5$\\
R6/019 & $12981635841$ & $16561$ & $-8475785$ & $-38944907523$ & $1$\\
R6/020 & $13250262917$ & $60976$ & $-14276440$ & $13250262917$ & $1$\\
R6/021 & $13346333243$ & $88816$ & $-26901080$ & $-13346333243$ & $1$\\
R6/022 & $17295531371$ & $29712$ & $-7491096$ & $-17295531371$ & $1$\\
R6/023 & $33039404549$ & $40432$ & $-3000664$ & $33039404549$ & $1$\\
R6/024 & $33265115083$ & $12976$ & $-7724440$ & $-33265115083$ & $1$\\
\end{longtable}}
\section{Comparisons on the 46 ordered tuples}
The period, the Taylor coefficient and the two determinants are rounded for orientation to six decimal places. Computations use the full enclosed values. For every row $t=1$. The last column gives the reciprocal square of the verified relative index, the value around which the input interval lies. Its presence does not assert an exact value of $Q_P$. The bounds on the difference from this rational number follow by dividing the last column of Table~\ref{tab:compare2} by $d^2$.

{\small\setlength{\tabcolsep}{4pt}
\renewcommand{\arraystretch}{.89}\begin{longtable}{@{}lrrrrrr@{}}
\toprule ID&$C$&$\Omega$&$A_r$&$R_P$&$R_S$&$1/d^2$\\\midrule\endhead
\bottomrule\endfoot
5077a1 & 1 & 4.151688 & 1.731850 & 0.417144 & 0.417144 & 1\\
234446a1 & 2 & 2.972672 & 8.943847 & 13.539104 & 1.504345 & 1/9\\
\midrule
R5/001 & 1 & 2.047641 & 30.285688 & 14.790528 & 14.790528 & 1\\
R5/002 & 1 & 1.821817 & 41.941234 & 23.021651 & 23.021651 & 1\\
R5/003 & 1 & 2.144975 & 29.656211 & 124.433099 & 13.825900 & 1/9\\
R5/004 & 4 & 1.690317 & 54.009820 & 7.988121 & 7.988121 & 1\\
R5/005 & 4 & 1.507391 & 62.217493 & 92.868622 & 10.318736 & 1/9\\
R5/006 & 4 & 1.486693 & 74.691599 & 12.560025 & 12.560025 & 1\\
R5/007 & 4 & 1.203669 & 37.097057 & 7.704994 & 7.704994 & 1\\
R5/008 & 4 & 1.265672 & 57.182652 & 101.654284 & 11.294920 & 1/9\\
R5/009 & 6 & 1.355096 & 58.631754 & 7.211267 & 7.211267 & 1\\
R5/010 & 1 & 1.759593 & 41.975298 & 23.855112 & 23.855112 & 1\\
R5/011 & 1 & 1.892522 & 41.009093 & 21.669012 & 21.669012 & 1\\
R5/012 & 1 & 1.904505 & 38.849585 & 183.589096 & 20.398788 & 1/9\\
R5/013 & 1 & 1.641812 & 43.531409 & 26.514240 & 26.514240 & 1\\
R5/014 & 1 & 1.936629 & 43.771537 & 22.601917 & 22.601917 & 1\\
R5/015 & 1 & 1.928436 & 39.883778 & 186.137367 & 20.681930 & 1/9\\
R5/016 & 1 & 1.639484 & 50.263135 & 30.657893 & 30.657893 & 1\\
R5/017 & 1 & 1.722643 & 42.721604 & 24.800038 & 24.800038 & 1\\
R5/018 & 1 & 1.665336 & 60.804843 & 36.512055 & 36.512055 & 1\\
R5/019 & 1 & 1.605896 & 51.692946 & 32.189478 & 32.189478 & 1\\
R5/020 & 1 & 1.510237 & 50.061722 & 33.148250 & 33.148250 & 1\\
\midrule
R6/001 & 4 & 1.174655 & 320.781163 & 614.442392 & 68.271377 & 1/9\\
R6/002 & 4 & 0.856207 & 262.119569 & 688.816191 & 76.535132 & 1/9\\
R6/003 & 2 & 1.280695 & 251.420661 & 883.421132 & 98.157904 & 1/9\\
R6/004 & 4 & 0.866524 & 227.257195 & 65.565732 & 65.565732 & 1\\
R6/005 & 16 & 0.563488 & 489.069870 & 488.212177 & 54.245797 & 1/9\\
R6/006 & 1 & 1.268334 & 263.592828 & 1870.434676 & 207.826075 & 1/9\\
R6/007 & 2 & 1.244949 & 244.399847 & 883.408941 & 98.156549 & 1/9\\
R6/008 & 8 & 0.643770 & 339.315436 & 65.884443 & 65.884443 & 1\\
R6/009 & 1 & 1.156718 & 184.131004 & 159.183945 & 159.183945 & 1\\
R6/010 & 12 & 0.551534 & 357.966706 & 486.778745 & 54.086527 & 1/9\\
R6/011 & 1 & 1.183410 & 178.644043 & 150.956969 & 150.956969 & 1\\
R6/012 & 1 & 1.260946 & 178.718503 & 1275.602909 & 141.733657 & 1/9\\
R6/013 & 2 & 1.157833 & 269.656651 & 116.448828 & 116.448828 & 1\\
R6/014 & 1 & 1.161921 & 230.897861 & 198.720837 & 198.720837 & 1\\
R6/015 & 1 & 1.148483 & 220.610238 & 192.088386 & 192.088386 & 1\\
R6/016 & 2 & 0.990158 & 257.815344 & 130.188932 & 130.188932 & 1\\
R6/017 & 2 & 1.091750 & 283.414091 & 1168.182707 & 129.798079 & 1/9\\
R6/018 & 1 & 1.264193 & 187.130070 & 3700.584714 & 148.023389 & 1/25\\
R6/019 & 2 & 0.984995 & 341.524887 & 173.363806 & 173.363806 & 1\\
R6/020 & 1 & 1.239351 & 218.727878 & 176.485833 & 176.485833 & 1\\
R6/021 & 1 & 1.259343 & 254.790700 & 202.320409 & 202.320409 & 1\\
R6/022 & 1 & 1.137034 & 247.316012 & 217.509867 & 217.509867 & 1\\
R6/023 & 1 & 1.033243 & 262.406734 & 253.964291 & 253.964291 & 1\\
R6/024 & 1 & 0.985898 & 275.294537 & 279.232213 & 279.232213 & 1\\
\end{longtable}}
\section{The general Lean declarations}
This is the complete source of \texttt{formal/Scaling.lean}. The companion file \texttt{Rows.lean} contains the 145 closed instances. The latter can be regenerated from the register and compared before either compilation or replay. The determinant laws are hypotheses, as explained in Section~\ref{sec:formalII}.
{\fontsize{9}{10.12}\selectfont\begin{verbatim}
import Std

/- Algebraic reductions for Paper II.  u/v ranges through nonzero rationals.
   a,b are the source c4,c6, and c,d the proposed target invariants.
   The discriminants are nonzero in the arithmetic application. -/
namespace PaperII
set_option autoImplicit false
set_option maxHeartbeats 1500000

def EqualJ (a b c d : Int) : Prop :=
  c^3 * (a^3 - b^2) = a^3 * (c^3 - d^2)

def Scale (a b c d : Int) : Prop :=
  ∃ u v : Int, u ≠ 0 ∧ v ≠ 0 ∧
    u^4 * a = v^4 * c ∧ u^6 * b = v^6 * d

def Root (k : Nat) (x y : Int) : Prop :=
  ∃ u v : Int, u ≠ 0 ∧ v ≠ 0 ∧ u^k * x = v^k * y

theorem equalJ_cross (a b c d : Int) :
    EqualJ a b c d ↔ c^3 * b^2 = a^3 * d^2 := by
  unfold EqualJ
  rw [Int.mul_sub, Int.mul_sub, Int.mul_comm (c^3) (a^3), Int.sub_right_inj]

theorem scale_implies_square (a b c d u v : Int) (hv : v ≠ 0)
    (h4 : u^4 * a = v^4 * c) (h6 : u^6 * b = v^6 * d) :
    u^2 * (b*c) = v^2 * (d*a) := by
  have hv4 : v^4 ≠ 0 := by
    simp only [Int.pow_succ, Int.pow_zero, Int.one_mul]
    exact Int.mul_ne_zero (Int.mul_ne_zero (Int.mul_ne_zero hv hv) hv) hv
  apply Int.eq_of_mul_eq_mul_right hv4
  calc
    u^2 * (b*c) * v^4 = (u^2*b) * (v^4*c) := by ac_rfl
    _ = (u^2*b) * (u^4*a) := by rw [h4]
    _ = u^6*b*a := by
      simp only [Int.pow_succ, Int.pow_zero, Int.one_mul]
      ac_rfl
    _ = v^6*d*a := by rw [h6]
    _ = v^2 * (d*a) * v^4 := by
      simp only [Int.pow_succ, Int.pow_zero, Int.one_mul]
      ac_rfl

theorem square_recovers_fourth (a b c d u v : Int)
    (hb : b ≠ 0) (hc : c ≠ 0) (hj : EqualJ a b c d)
    (h : u^2 * (b*c) = v^2 * (d*a)) :
    u^4 * a = v^4 * c := by
  have hbc := Int.mul_ne_zero hb hc
  have cross := (equalJ_cross a b c d).mp hj
  apply Int.eq_of_mul_eq_mul_right (Int.mul_ne_zero hbc hbc)
  calc
    u^4 * a * ((b*c)*(b*c)) = (u^2*(b*c)) * (u^2*(b*c)) * a := by
      simp only [Int.pow_succ, Int.pow_zero, Int.one_mul]
      ac_rfl
    _ = (v^2*(d*a)) * (v^2*(d*a)) * a := by rw [h]
    _ = v^4 * (a^3*d^2) := by
      simp only [Int.pow_succ, Int.pow_zero, Int.one_mul]
      ac_rfl
    _ = v^4 * (c^3*b^2) := by rw [cross]
    _ = v^4 * c * ((b*c)*(b*c)) := by
      simp only [Int.pow_succ, Int.pow_zero, Int.one_mul]
      ac_rfl

theorem square_recovers_sixth (a b c d u v : Int) (hc : c ≠ 0)
    (h : u^2 * (b*c) = v^2 * (d*a)) (h4 : u^4*a = v^4*c) :
    u^6*b = v^6*d := by
  apply Int.eq_of_mul_eq_mul_right hc
  calc
    u^6*b*c = u^4*(u^2*(b*c)) := by
      simp only [Int.pow_succ, Int.pow_zero, Int.one_mul]
      ac_rfl
    _ = u^4*(v^2*(d*a)) := by rw [h]
    _ = v^2*d*(u^4*a) := by ac_rfl
    _ = v^2*d*(v^4*c) := by rw [h4]
    _ = v^6*d*c := by
      simp only [Int.pow_succ, Int.pow_zero, Int.one_mul]
      ac_rfl

theorem common_scale_iff (a b c d : Int) (hb : b ≠ 0) (hc : c ≠ 0)
    (hj : EqualJ a b c d) :
    Scale a b c d ↔ Root 2 (b*c) (d*a) := by
  constructor
  · rintro ⟨u,v,hu,hv,h4,h6⟩
    exact ⟨u,v,hu,hv,scale_implies_square a b c d u v hv h4 h6⟩
  · rintro ⟨u,v,hu,hv,h⟩
    have h4 := square_recovers_fourth a b c d u v hb hc hj h
    exact ⟨u,v,hu,hv,h4,square_recovers_sixth a b c d u v hc h h4⟩

theorem zero_j_iff (b d : Int) : Scale 0 b 0 d ↔ Root 6 b d := by
  constructor
  · rintro ⟨u,v,hu,hv,_,h6⟩
    exact ⟨u,v,hu,hv,h6⟩
  · rintro ⟨u,v,hu,hv,h6⟩
    exact ⟨u,v,hu,hv,by simp only [Int.mul_zero],h6⟩

theorem j1728_iff (a c : Int) : Scale a 0 c 0 ↔ Root 4 a c := by
  constructor
  · rintro ⟨u,v,hu,hv,h4,_⟩
    exact ⟨u,v,hu,hv,h4⟩
  · rintro ⟨u,v,hu,hv,h4⟩
    exact ⟨u,v,hu,hv,h4,by simp only [Int.mul_zero]⟩

/- Matrix and scalar laws are explicit. No elliptic-curve, height or
   determinant library is assumed by this conditional result. -/
theorem gram_square {M K : Type} [Mul M] [Mul K] [Neg K]
    (det : M → K) (T : M → M) (A G H : M) (d : K)
    (mulDet : ∀ X Y, det (X * Y) = det X * det Y)
    (trDet : ∀ X, det (T X) = det X)
    (assoc : ∀ x y z : K, (x*y)*z = x*(y*z))
    (comm : ∀ x y : K, x*y = y*x)
    (minus : ∀ x y : K, (-x)*(-y) = x*y)
    (basis : H = T A * G * A)
    (idx : det A = d ∨ det A = -d) :
    det H = (d*d) * det G := by
  rw [basis, mulDet, mulDet, trDet, assoc, comm (det G) (det A), ← assoc]
  cases idx with
  | inl pos => rw [pos]
  | inr neg => rw [neg, minus]

#print axioms equalJ_cross
#print axioms scale_implies_square
#print axioms square_recovers_fourth
#print axioms square_recovers_sixth
#print axioms common_scale_iff
#print axioms zero_j_iff
#print axioms j1728_iff
#print axioms gram_square
end PaperII

namespace PaperII
structure LocalBounds where
  prime : Nat
  f : Nat
  v : Nat
  bound : f ≤ v

def factorN : List LocalBounds → Nat
  | [] => 1
  | s :: tail => s.prime ^ s.f * factorN tail

def factorDelta : List LocalBounds → Nat
  | [] => 1
  | s :: tail => s.prime ^ s.v * factorDelta tail

theorem local_product (xs : List LocalBounds) :
    factorN xs ∣ factorDelta xs := by
  induction xs with
  | nil => exact Nat.dvd_refl 1
  | cons s tail ih =>
    exact Nat.mul_dvd_mul (Nat.pow_dvd_pow s.prime s.bound) ih

theorem divides_from_local (N delta : Int) (xs : List LocalBounds)
    (hn : N.natAbs = factorN xs) (hd : delta.natAbs = factorDelta xs) :
    N ∣ delta := by
  apply Int.natAbs_dvd_natAbs.mp
  rw [hn, hd]
  exact local_product xs

#print axioms local_product
#print axioms divides_from_local
end PaperII
\end{verbatim}}
\clearpage
\section{Prime exclusions by model}\label{ap:schedule}
Each row of the schedule specifies the input by its label in Appendix B. The route and line locate the record in \texttt{routes}$k$\texttt{.jsonl} of \cite{seriesIIA}, with lines numbered from one. The signed determinant uses $P=SD$. The column headed $B$ bounds the residual index $[M:S]$, whereas the last column gives $[M:P]$ using the inputs of Proposition~\ref{prop:join}. The dash means that $B=1$.

\subsection*{The controls and the rank-five selection}

\begin{center}
\small\renewcommand{\arraystretch}{1.20}
\begin{tabular*}{\linewidth}{@{\extracolsep{\fill}}lr r r r l r@{}}
\toprule
Model & Route/line & $\det D$ & $h_0$ & $B$ & Required primes & $[M:P]$ \\
\midrule
5077a1 & 0/1 & $-1$ & 0.668 & 1 & --- & 1 \\
234446a1 & 1/1 & $-3$ & 0.983 & 2 & 2 & 3 \\
\addlinespace[3pt]
R5/001 & 2/1 & $1$ & 2.104 & 1 & --- & 1 \\
R5/002 & 3/1 & $-1$ & 2.252 & 1 & --- & 1 \\
R5/003 & 0/2 & $3$ & 1.927 & 2 & 2 & 3 \\
R5/004 & 1/2 & $-1$ & 1.478 & 3 & 2, 3 & 1 \\
R5/005 & 2/2 & $3$ & 1.822 & 2 & 2 & 3 \\
\addlinespace[3pt]
R5/006 & 3/2 & $-1$ & 1.856 & 2 & 2 & 1 \\
R5/007 & 0/3 & $1$ & 0.823 & 12 & 2, 3, 5, 7, 11 & 1 \\
R5/008 & 1/3 & $3$ & 1.585 & 3 & 2, 3 & 3 \\
R5/009 & 2/3 & $-1$ & 1.314 & 3 & 2, 3 & 1 \\
R5/010 & 3/3 & $1$ & 2.278 & 1 & --- & 1 \\
\addlinespace[3pt]
R5/011 & 0/4 & $-1$ & 2.305 & 1 & --- & 1 \\
R5/012 & 1/4 & $-3$ & 2.238 & 1 & --- & 3 \\
R5/013 & 2/4 & $1$ & 2.442 & 1 & --- & 1 \\
R5/014 & 3/4 & $-1$ & 2.133 & 2 & 2 & 1 \\
R5/015 & 0/5 & $-3$ & 2.073 & 2 & 2 & 3 \\
\addlinespace[3pt]
R5/016 & 1/5 & $-1$ & 2.365 & 1 & --- & 1 \\
R5/017 & 2/5 & $1$ & 2.444 & 1 & --- & 1 \\
R5/018 & 3/5 & $-1$ & 2.490 & 1 & --- & 1 \\
R5/019 & 0/6 & $-1$ & 2.464 & 1 & --- & 1 \\
R5/020 & 1/6 & $1$ & 2.602 & 1 & --- & 1 \\
\bottomrule
\end{tabular*}
\end{center}

\paragraph{Replaying the control.} On $234446\mathrm{a}1$ the supplied tuple is $(-10,7),(-9,19),(-8,23),(0,17)$. Its relative index is three. Starting instead with the enlarged tuple, even after negating individual generators, gives index one. The curve equation alone therefore does not identify the quantity under comparison.

\paragraph{Reading the bounds.} The CSV retains the rational upper endpoint $U$ rather than its rounded decimal display in Appendix B. To reproduce $B$, check $B^2 h_0^r\le\Gamma_r U<(B+1)^2 h_0^r$ with the stored fractions. The prime list consists of all primes through $B$.
\clearpage
\subsection*{The rank-six selection}
For this table $\Gamma_6=64/3$. The unique test at thirteen belongs to R6/004. The largest regulator ratio occurs on a different curve, R6/018, where the old determinant is twenty-five times the enlarged determinant.

\begin{center}
\small\renewcommand{\arraystretch}{1.20}
\begin{tabular*}{\linewidth}{@{\extracolsep{\fill}}lr r r r l r@{}}
\toprule
Model & Route/line & $\det D$ & $h_0$ & $B$ & Required primes & $[M:P]$ \\
\midrule
R6/001 & 2/6 & $-3$ & 2.197 & 3 & 2, 3 & 3 \\
R6/002 & 3/6 & $-3$ & 2.416 & 2 & 2 & 3 \\
R6/003 & 0/7 & $-3$ & 2.539 & 2 & 2 & 3 \\
R6/004 & 1/7 & $1$ & 1.380 & 14 & 2, 3, 5, 7, 11, 13 & 1 \\
R6/005 & 2/7 & $3$ & 1.996 & 4 & 2, 3 & 3 \\
R6/006 & 3/7 & $-3$ & 2.409 & 4 & 2, 3 & 3 \\
\addlinespace[3pt]
R6/007 & 0/8 & $3$ & 2.730 & 2 & 2 & 3 \\
R6/008 & 1/8 & $1$ & 1.570 & 9 & 2, 3, 5, 7 & 1 \\
R6/009 & 2/8 & $-1$ & 3.199 & 1 & --- & 1 \\
R6/010 & 3/8 & $-3$ & 1.581 & 8 & 2, 3, 5, 7 & 3 \\
R6/011 & 0/9 & $1$ & 3.185 & 1 & --- & 1 \\
R6/012 & 1/9 & $3$ & 3.042 & 1 & --- & 3 \\
\addlinespace[3pt]
R6/013 & 2/9 & $-1$ & 2.985 & 1 & --- & 1 \\
R6/014 & 3/9 & $1$ & 3.225 & 1 & --- & 1 \\
R6/015 & 0/10 & $-1$ & 3.231 & 1 & --- & 1 \\
R6/016 & 1/10 & $1$ & 2.925 & 2 & 2 & 1 \\
R6/017 & 2/10 & $-3$ & 2.917 & 2 & 2 & 3 \\
R6/018 & 3/10 & $5$ & 2.732 & 2 & 2 & 5 \\
\addlinespace[3pt]
R6/019 & 0/11 & $-1$ & 2.947 & 2 & 2 & 1 \\
R6/020 & 1/11 & $1$ & 3.058 & 2 & 2 & 1 \\
R6/021 & 2/11 & $1$ & 2.989 & 2 & 2 & 1 \\
R6/022 & 3/11 & $1$ & 3.276 & 1 & --- & 1 \\
R6/023 & 0/12 & $1$ & 3.352 & 1 & --- & 1 \\
R6/024 & 1/12 & $1$ & 3.471 & 1 & --- & 1 \\
\bottomrule
\end{tabular*}
\end{center}

\paragraph{An audit independent of decimal formatting.}
The signed generator test uses coordinates, while the threshold uses the rational upper endpoint. For the latter test, the stored quantities for R6/004 satisfy $196h_0^6\le (64/3)U<225h_0^6$. Hence 13 is required and 17 is excluded without a local computation. The prime 13 cannot be omitted on the evidence of the five smaller primes alone.

\paragraph{Scope of the final column.}
The input and enlarged lists agree as subgroups whenever $|\det D|=1$, even if the points appear in a different order. The separate inference $S=M$ uses the rank, lower-height and local information in \cite{seriesXXXV}. None of the entries was obtained by rounding a conjectural group order.
\clearpage
\subsection*{Six reductions at the prime 13 on R6/004}
In this subsection the tested prime is $p=13$, and $q$ denotes an auxiliary prime. The bound $B=14$ permits $13$ as a divisor of the residual index. We isolate the corresponding row in \texttt{extra\_witnesses.json} of \cite{seriesXXXV}. Its starting space is $S/13S$ of dimension six. The table counts lines rather than nonzero vectors, since scalar multiples impose the same divisibility condition.
\begin{center}
\small\renewcommand{\arraystretch}{1.25}
\begin{tabular*}{.98\linewidth}{@{\extracolsep{\fill}}rrrrr@{}}
\toprule
$q$ & $\#E(\F_q)$ & Before & After & Remaining dimension \\
\midrule
7   & 13  & 402,234 & 30,941 & 5 \\
19  & 26  & 30,941  & 2,380  & 4 \\
73  & 78  & 2,380   & 183    & 3 \\
103 & 117 & 183     & 14     & 2 \\
457 & 494 & 14      & 1      & 1 \\
503 & 533 & 1       & 0      & 0 \\
\bottomrule
\end{tabular*}
\end{center}

\paragraph{A necessary number of sites.}
For these recorded orders, $13$ divides $\#E(\F_q)$ exactly once. By the structure theorem for finite abelian groups,
$E(\F_q)/13E(\F_q)$ has dimension one over $\F_{13}$. Consequently each reduction can remove at most one dimension. Intersecting any five of the six kernels leaves dimension at least one, regardless of the order chosen. Six sites are necessary within this list. This argument does not exclude shorter certificates using sites with larger quotient dimension.

\paragraph{A check on the stored counts.}
A vector space of dimension $k$ over $\F_{13}$ has
\[
    C_k=(13^k-1)/12
\]
lines. The count starts at $C_6=402234$. Each recorded transition has $C_{k-1}$ survivors, and $C_k=13C_{k-1}+1$. This verifies the dimensions in the last column. The final kernel is zero on the supplied trace. Thus each of the six sites is essential to this particular certificate. If any one is dropped, the other five independent linear conditions leave exactly one projective line.

\paragraph{What this audit can detect.}
The supplemental check reads the trace from the pinned archive, checks good reduction against the stored discriminant, verifies the valuation of each listed order and recomputes the two counts in every row. A missing step or a changed count fails the check. The counts alone cannot establish the images of the points. The curve arithmetic and validity of the reduction maps remain inputs from \cite{seriesXXXV}.

\paragraph{Relation to the original prime table.}
Section 8 used the same prime list on every curve. Applying the global bounds first identifies 45 required pairs already covered there. The six sites above concern just the remaining pair. No additional conclusion about the order of vanishing is used in this reduction.
\end{document}